\documentclass[a4paper,12pt]{amsart}
\usepackage{amsmath,amssymb,amsthm,leftidx}
\usepackage{hyperref}
\usepackage{xcolor}
\definecolor{chg}{rgb}{0,0.5,0.15}

\newcommand{\ev}{\operatorname{ev}}

\newcommand{\Crit}{\operatorname{Crit}}

\newcommand{\loc}{\operatorname{loc}}

\newcommand{\del}{\partial}

\newcommand{\pr}{\mathrm{pr}}

\newcommand{\IC}{\operatorname{\mathbb{C}}}
\newcommand{\IZ}{\operatorname{\mathbb{Z}}}

\newcommand{\IR}{\operatorname{\mathbb{R}}}
\newcommand{\IN}{\operatorname{\mathbb{N}}}

\newtheorem{maintheorem}{Main Theorem}
\newtheorem{theorem}{Theorem}[section]
\newtheorem{proposition}[theorem]{Proposition}

\newtheorem{definition}[theorem]{Definition}
\newtheorem{lemma}[theorem]{Lemma}
\newtheorem{corollary}[theorem]{Corollary}
\newtheorem{remark}[theorem]{Remark}

\title{The Arnold conjecture for Hamiltonian field theories on closed Riemann surfaces}
\author{Luca Asselle, Oliver Fabert}
\thanks{L. Asselle, Ruhr-Universit\"at Bochum, Germany. Email: luca.asselle@rub.de \\ \indent O. Fabert, VU Amsterdam, The Netherlands. Email: o.fabert@vu.nl}
\begin{document}
\maketitle

\begin{abstract}
In this paper we prove a version of the Arnold conjecture for Hamiltonian
field theories on an arbitrary closed Riemann surface $\Sigma$ in the
framework of complex-regularized multisymplectic (CRMS) geometry. In the case of the flat target torus $\mathbb T^{2n}$,
we show that, for a natural class of Hamiltonian sections containing the Hamiltonian of harmonic maps, the resulting Hamilton equation admits at least $2n+1$ distinct solutions in each
homotopy class of maps $\Sigma\to\mathbb T^{2n}$. Although the target is flat, the geometry of $\Sigma$ plays an essential role in the Floer-theoretic proof. The momentum takes values in a bundle twisted by $T\Sigma$, whose curvature prevents the use of the maximum principle
to obtain the required a priori $C^0$-bounds when $\Sigma$
has genus at least two. 
\end{abstract}

\tableofcontents
\markboth{L. Asselle, O. Fabert}{Arnold conjecture for Hamiltonian field theories} 


\vspace{-8mm}

\section{Introduction}

\label{sec:introduction}

The Arnold conjecture is one of the central problems in
symplectic geometry, predicting lower bounds for the number
of periodic orbits of Hamiltonian systems in terms of
topological invariants. Efforts to establish it, including the foundational contribution of Conley and Zehnder \cite{CZ83}, led Floer in the 1980's to the development of \textit{Floer homology}
\cite{Flo88,Flo89}, which has become since then a fundamental tool
in symplectic geometry and beyond.
We refer to \cite{Gol20} for an overview of the different
versions of the Arnold conjecture. 

Among the fundamental examples of symplectic manifolds is the cotangent bundle $T^*Q$ of a closed manifold $Q$, equipped with its canonical symplectic form $\mathrm d p\wedge \mathrm d q$. Hamiltonian flows on $T^*Q$ include geodesic flows, which are obtained by taking the kinetic energy of a Riemannian metric on $Q$ as the Hamiltonian function.
The noncompactness of cotangent bundles calls for growth
conditions in the momentum variables to obtain Arnold-type
bounds on the number of periodic orbits. A natural class,
containing kinetic Hamiltonians, is given by fibrewise asymptotically quadratic Hamiltonians.
In this setting, Cieliebak \cite{Cie94} established lower bounds
on the number of $1$-periodic orbits in each free homotopy
class in terms of the topology of the corresponding component
of the free loop space $\Lambda Q$.
In particular, for the flat torus $\mathbb T^n$, every
component of $\Lambda\mathbb T^n$ is homotopy equivalent
to $\mathbb T^n$, yielding at least
$\operatorname{cl}(\mathbb T^n)+1=n+1$ periodic orbits
in every free homotopy class.

\vspace{2mm}

In this paper we prove an analogue of Cieliebak's result for Hamiltonian
field theories on a closed surface, when the target $Q$ is a flat torus. Loops $q\colon S^1\to Q$ are replaced by maps
$q\colon\Sigma\to Q$ from a closed Riemann surface $(\Sigma,j)$, and closed
geodesics by harmonic maps. We work in the complex-regularized
multisymplectic (CRMS) formalism of \cite{BF26}, which will be recalled and further developed in Sections~\ref{sec:preliminaries} and~\ref{sec:3}.

Thus, let $Q=\mathbb T^{2n}$ carry its standard
flat K\"ahler structure. The role of the cotangent bundle
is played by the \textit{complex-regularized multimomentum
bundle} $\kappa_W:W\to\Sigma\times\mathbb T^{2n}$, whose fibres are 
\[
  W_{(t,q)}
  \cong \operatorname{Hom}_{\mathbb C}
  \bigl(T_q^{1,0}\mathbb T^{2n},T_t^{1,0}\Sigma\bigr), \quad (t,q) \in \Sigma \times \mathbb T^{2n}.
\]
The total space $W$  carries a canonical three-form $\Omega_{h_0}$
encoding the CRMS structure; see Section~2.1.
We emphasize that we do not employ the multimomentum bundle from the standard approaches to Hamiltonian field theories \cite{DLSV15,Mars99}, but use instead the framework from \cite{BF26,BF24} which is designed to make the $L^2$-gradient flow equation of the  multisymplectic Hamiltonian action elliptic. 
After composition with the projection onto the first factor, we obtain the bundle
$$\sigma^C:=\operatorname{pr}_\Sigma\circ\kappa_W:W\to\Sigma.$$
Choosing an oriented orthonormal frame $(e,je)$ of $T_t\Sigma$, $t\in \Sigma$, 
identifies the fibre $W_t$ with the holomorphic cotangent
bundle $T^{*1,0}\mathbb T^{2n}$. Under this identification,
contracting $\Omega_{h_0}$ with the lifts of $e$ and $je$ recovers, up to signs, the real and
imaginary part of the canonical
holomorphic symplectic form of $T^{*1,0}\mathbb T^{2n}$; see Section~\ref{sec:3}.
This provides a deep connection between the CRMS formalism and holomorphic symplectic
geometry \cite{Beau11}, while retaining the real-valued
smooth Hamiltonians needed to describe classical field
equations such as the nonlinear Laplace equation.
As showed in \cite{BF24}, holomorphic Hamiltonians still play an important role in the CRMS formalism, where they generate symmetries.

As explained in Remark~2.8, a conformal change of metric in $\Sigma$
can be absorbed into the Hamiltonian perturbation. We therefore fix
a metric $g_\Sigma$ of constant Gaussian curvature
$K_\Sigma$ in the conformal class determined by $j$. Together with the standard metric on $\mathbb T^{2n}$,
$g_\Sigma$ induces a Hermitian metric on $W$.
Writing $|\cdot|$ for the corresponding fiber norm, we define
the kinetic\footnote{While we are studying statical rather than dynamical problems, we choose this terminology to stress the connection with the symplectic case.} Hamiltonian
\[
  H_{\mathrm{kin}}:W\to \IR, \quad H_{\mathrm{kin}}(w):=\tfrac12|w|^2
\]
and consider Hamiltonians of the form $H=H_{\mathrm{kin}}+F,$
where $F$ is smooth and $C^2$-bounded. A \textit{solution} of $H$ is a section $Z\in \Gamma(\sigma^C)$ satisfying the CRMS-Hamilton equations \eqref{eq:solutionfofh} defined by $H$, or equivalently, a critical point of the multisymplectic Hamiltonian action $\mathbb A_H$ defined in \eqref{eq:Hamiltonianaction}. For $F=0$, solutions correspond to harmonic maps, see Proposition \ref{prop:harmonic}. 
Notice that every $Z\in \Gamma(\sigma^C)$ determines a homotopy class in
$[\Sigma,\mathbb T^{2n}]$ by composition with $\text{pr}_{\mathbb T^{2n}}\circ \kappa_W$.

\begin{maintheorem}[Theorem~\ref{thm:mainsection4}]
Let $(\Sigma,j)$ be a closed Riemann surface and let
$\mathbb T^{2n}$ carry its standard flat K\"ahler structure.
For every smooth $C^2$-bounded perturbation $F$ of
$H_{\mathrm{kin}}$, the associated CRMS-Hamilton equations \eqref{eq:solutionfofh}
admit at least $\mathrm{cl}(\mathbb T^{2n})+1 = 2n+1$ distinct solutions $Z\in \Gamma(\sigma^C)$
in each homotopy class in 
$[\Sigma,\mathbb T^{2n}]$.
\end{maintheorem}

The theorem extends \cite[Theorem~7.2]{BF24}, which treats
the flat domain $\Sigma=\mathbb T^2$ and the trivial
homotopy class, to arbitrary closed Riemann surfaces
and arbitrary homotopy classes. Related results were established in \cite{GH12,GH13} using finite-dimensional reduction.
The proof follows the Floer-theoretic cup-length argument
of \cite{AH16}, as adapted to Hamiltonian field theories
in \cite{BF24}. The role of pseudoholomorphic curves is here played
by sections of the bundle
$\operatorname{pr}_{\Sigma}^*W\to\IR\times\Sigma$
satisfying the perturbed pseudo-Fueter equation
\eqref{eq:pseudoFueter}, namely the negative
$L^2$-gradient flow equation of the multisymplectic Hamiltonian
action with respect to a CRMS-compatible structure; see Subsection~2.2.
In the specific case of the theorem above, such a  structure is given fibrewise by the standard
hyperk\"ahler structure on $T^*\mathbb T^{2n}$.
Hence \eqref{eq:pseudoFueter} falls within the theory of
perturbed Fueter sections \cite{Wal17}. Fueter sections are central objects also in several other geometric contexts, for instance in higher-dimensional gauge theory \cite{WalG2}. Furthermore, there is an immediate link between our approach and  the holomorphic Floer theory program initiated in \cite{DR23}, \cite{KS26}: in both cases, the Floer maps are given by (perturbed) Fueter maps. The latter also has conjectural connections with mirror symmetry \cite{DR23} and
Donaldson-Thomas theory \cite{Bou25}.

Applying the compactness theory of \cite{Wal17} beyond the flat-domain setting
of \cite{BF24} requires however new a priori estimates
ensuring confinement and local energy control.
Although the target is flat, the momentum takes values
in a bundle  twisted by $T^{1,0}\Sigma$. The connection induced by $g_\Sigma$ therefore contributes a term involving $K_\Sigma$ to the Bochner identity \eqref{eq:bochner-P}. For surfaces of genus at least two, this term prevents the maximum-principle from giving the required $C^0$-bounds. We overcome this difficulty by combining a mean value
inequality with the Floer energy estimate, following
the strategy of \cite[Section~7]{AB26}. 
More precisely, we obtain an integral bound for the momentum from the Floer energy and the spectral decomposition of the momentum operator. This supplies the integral control required by the mean value inequality, without a sign restriction on $K_\Sigma$.
Related estimates appear in the work \cite[Section~4.1]{EL24} on Fueter sections of monopole bundles. Given the important role of hyperk\"ahler bundles with noncompact
fibres in mathematical physics, see e.g.~\cite{Hi87,Na94},
we expect the methods developed here to be useful in other
problems involving Fueter sections.
Once the a priori bounds are established,
we combine Walpuski's compactness theory, the
tangent-map construction of \cite{Esf23}, and the geometry of the flat fibres to exclude bubbling and non-removable singularities.

\begin{remark}
The role of the domain geometry appears also in related settings, e.g. the hyperk\"ahler Floer theory of \cite{HNS09}. For unit tangent bundles of hyperbolic surfaces, the authors observe that their energy identity does not provide the control needed for compactness.
Salamon subsequently extended the flat-target theory
to general closed oriented three-manifolds equipped
with a regular divergence-free frame \cite{Sal13}.
\end{remark}

\vspace{2mm}

The geometric constructions underlying the proof extend
to arbitrary K\"ahler targets $Q$. However, the
CRMS-compatible structure needed to define the
gradient-flow equation \eqref{eq:gradientflow} is
in general only almost hyperk\"ahler in the fibres,
placing \eqref{eq:gradientflow} beyond the scope of Walpuski's
compactness theory \cite{Wal17}.
In Section~3 we show that, when the K\"ahler metric
on $Q$ is real analytic, the Feix--Kaledin construction
\cite{Fei01,Kal99b} provides a CRMS-compatible structure that is fibrewise
hyperk\"ahler near the zero section in $W$. We also give an explicit description for locally
Hermitian symmetric spaces. Therefore, at least near the zero-section, Equation \eqref{eq:gradientflow} can be interpreted
as a perturbed Fueter equation.

 \medskip\noindent\emph{Organization.} Section~\ref{sec:preliminaries} recalls the CRMS
formalism, introduces the multisymplectic Hamiltonian action  and the perturbed pseudo-Fueter equation associated with a compatible structure, and briefly discusses the topology of the space $C^0(\Sigma,\mathbb T^{2n})$. Section~\ref{sec:3} contains the construction of compatible
fibrewise hyperk\"ahler structures. Section \ref{sec:Arnold} contains a statement of the main theorem and an outline of the proof strategy. The needed compactness,  Fredholmness and transversality properties are then established in Section~\ref{sec:compactness} and Section~\ref{sec:Fredholm} respectively.


\section{Preliminaries}

\label{sec:preliminaries}


\subsection{The CRMS formalism.}

\label{subsec:CRMS}

We start with recalling the underlying geometric framework from \cite{BF26}, which itself builds on \cite{DLSV15}. Let \((\Sigma,j)\) be a closed Riemann surface, equipped with
a metric \(g_\Sigma\) of constant Gaussian curvature
\(K_\Sigma\in\IR\) in the conformal class determined by \(j\). For $(Q,\mathfrak i,g_Q)$ a K\"ahler\footnote{The CRMS formalism itself can be developed for
an arbitrary complex manifold $Q$. The K\"ahler assumption ensures that, for the kinetic Hamiltonian, the corresponding CRMS Hamilton
equations recover the harmonic map equation.}
manifold, we consider the trivial bundle
\[
Y:=\Sigma\times Q \longrightarrow \Sigma
\]
with product complex structure $i_Y:=j\oplus \mathfrak i$.
We define the extended multimomentum bundle $\kappa: \Lambda_2^2(Y)\to Y$ by 
$$\Lambda_2^2(Y) := \Big \{\sigma \in \Lambda^2(Y)\ \Big |\ \sigma (u,v) =0, \ \forall u,v\in \ker \mathrm d \pi\Big \}.$$
Here, $\Lambda^2(Y)$ is the bundle of $2$-forms over $Y$.
Using the complex structure $i$ on $Y$, we further define the subbundle $\kappa: \Lambda^C(Y)\to Y$ by
$$\Lambda^C(Y) := \Big \{\lambda \in \Lambda_2^2(Y)\ \Big |\ \lambda(i_Y\cdot,i_Y\cdot) = \lambda\Big \}.$$
The tautological form on $\Lambda_2^2(Y)$, defined by
$$\Theta_\lambda := \kappa^* \lambda, \quad \forall \lambda \in \Lambda_2^2(Y),$$
and the \textit{canonical multisymplectic form} $\Omega:= \mathrm d \Theta$ restrict to a 
2-form resp. 3-form on $\Lambda^C(Y)$, which we still denote by $\Theta$ and $\Omega$. The latter is called the \textit{complex regularized multisymplectic} (CRMS) form on $\Lambda^C(Y)$. 

Since $\pi^*\Lambda^2(\Sigma) \subset \Lambda^C(Y)$, we may define the \textit{complex-regularized multimomentum bundle} (\textit{CRMS bundle}, for short) $\kappa_W:W\to Y$,
\begin{equation}
W:= \frac{\Lambda^C(Y)}{\pi^* \Lambda^2(\Sigma)},
\label{eq:CRMSbundle}
\end{equation}
and denote by $\mu^C : \Lambda^C(Y) \to W$ the canonical projection. 

We next describe \(\Lambda^C(Y)\) and \(W\) in local coordinates,
and then identify \(W\) intrinsically.
Choose local holomorphic coordinates \(t=t_1+it_2\) on
\(\Sigma\) and \(\mathbf q=\mathbf q_1+i\mathbf q_2\) on \(Q\),
so that
\[
  j\del_{t_1}=\del_{t_2},
  \qquad
  \mathfrak i\del_{\mathbf q_1}=\del_{\mathbf q_2}.
\]
In local coordinates, the area form induced by \(g_\Sigma\) is given by
\[
  \nu_\Sigma=\rho(t)\,\mathrm dt_1\wedge\mathrm dt_2.
\]
The induced local coordinates on $\Lambda_2^2(Y)$ are
\[
(t_1,t_2,\mathbf q_1,\mathbf q_2,
 \mathbf p_{1,1},\mathbf p_{1,2},
 \mathbf p_{2,1},\mathbf p_{2,2},p),
\]
and every element of the fiber over
$(t_1,t_2,\mathbf q_1,\mathbf q_2)$ can be written as
\begin{align*}
\lambda
={}&
p\,\mathrm dt_1\wedge\mathrm dt_2
+\mathbf p_{1,1}\,\mathrm d\mathbf q_1\wedge\mathrm dt_2
-\mathbf p_{1,2}\,\mathrm d\mathbf q_1\wedge\mathrm dt_1
\\
&+
\mathbf p_{2,1}\,\mathrm d\mathbf q_2\wedge\mathrm dt_2
-\mathbf p_{2,2}\,\mathrm d\mathbf q_2\wedge\mathrm dt_1 .
\end{align*}
The condition
\[
\lambda(i_Y\cdot,i_Y\cdot)=\lambda
\]
is equivalent to
\[
\mathbf p_{1,1}=\mathbf p_{2,2},
\qquad
\mathbf p_{1,2}=-\mathbf p_{2,1}.
\]
Hence, setting
\[
\mathbf p_1:=\mathbf p_{1,1}=\mathbf p_{2,2},
\qquad
\mathbf p_2:=-\mathbf p_{1,2}=\mathbf p_{2,1},
\]
we obtain local coordinates 
$(t_1,t_2,\mathbf q_1,\mathbf q_2,\mathbf p_1,\mathbf p_2,p)$
on $\Lambda^C(Y)$, in which
$$\lambda = p\mathrm dt_1\wedge \mathrm dt_2 + \big (\mathbf p_1 \mathrm d \mathbf q_1 + \mathbf p_2 \mathrm d \mathbf q_2 \big ) \wedge \mathrm dt_2 - \big (\mathbf p_1 \mathrm d \mathbf q_2 - \mathbf p_2 \mathrm d \mathbf q_1\big) \wedge \mathrm dt_1.$$
Consequently, $(t_1,t_2,\mathbf q_1,\mathbf q_2,\mathbf p_1,\mathbf p_2)$
are local coordinates on $W$, and every element of the fiber over $(t_1,t_2,\mathbf q_1,\mathbf q_2)$ can be written as 
$$\lambda = \big (\mathbf p_1 \mathrm d \mathbf q_1 + \mathbf p_2 \mathrm d \mathbf q_2 \big ) \wedge \mathrm dt_2 - \big (\mathbf p_1 \mathrm d \mathbf q_2 - \mathbf p_2 \mathrm d \mathbf q_1\big) \wedge \mathrm dt_1.$$

As shown in [BF25, Proposition~4.1], $W$ carries a natural complex
structure $I$ for which
\begin{equation}
\sigma^C:=\pi\circ\kappa_W:(W,I)\to(\Sigma,j)
\label{eq:holomorphicbundle}
\end{equation}
is holomorphic. In what follows we denote by
$V^C:=\ker (\mathrm d\sigma^C)$
the vertical bundle. The following proposition gives an intrinsic
description of $W$ in the present product setting.

\begin{proposition}
\label{prop:identification}
The metric \(g_\Sigma\) induces a natural isomorphism
of complex vector bundles over \(Y\),
\[
W
\cong
\operatorname{Hom}_{\IC}
\left(
\pr_Q^*T^{1,0}Q,
\pr_\Sigma^*T^{1,0}\Sigma
\right).
\]
In particular, for $(t,\mathbf q)\in Y$,
\[
W_{(t,\mathbf q)}
\cong
\operatorname{Hom}_{\IC}
\left(
T_{\mathbf q}^{1,0}Q,
T_t^{1,0}\Sigma
\right).
\]
\end{proposition}

\begin{proof}
Since
\[
T_{(t,\mathbf q)}Y
=
T_t\Sigma\oplus T_{\mathbf q}Q,
\]
the defining condition of $\Lambda_2^2(Y)$ gives the canonical
decomposition
\[
\Lambda_2^2(Y)_{(t,\mathbf q)}
\cong
\Lambda^2T_t^*\Sigma
\oplus
\left(
T_t^*\Sigma\otimes_{\IR}T_{\mathbf q}^*Q
\right).
\]
The first summand is precisely the part which is quotiented out in  $W$. Hence $W_{(t,\mathbf q)}$ is identified with the space
of mixed tensors
\[
B\in T_t^*\Sigma\otimes_{\IR}T_{\mathbf q}^*Q
\]
satisfying
\[
B(ju,\mathfrak i v)=B(u,v).
\]
After complexification, this condition implies that $B$ vanishes on
\[
T_t^{1,0}\Sigma\times T_{\mathbf q}^{1,0}Q
\qquad\text{and}\qquad
T_t^{0,1}\Sigma\times T_{\mathbf q}^{0,1}Q.
\]
Since \(B\) is real, restriction to
\(T_t^{0,1}\Sigma\times T_{\mathbf q}^{1,0}Q\)
gives a linear isomorphism
\[
  W_{(t,\mathbf q)}
  \cong T_{\mathbf q}^{*1,0}Q\otimes_{\IC}T_t^{*0,1}\Sigma,
\]
which is also complex-linear because on \(T_t^{0,1}\Sigma\times T_{\mathbf q}^{1,0}Q\) we have 
$$(IB)(u,v)=B(u,\mathfrak i v)=iB(u,v).$$
Noticing that contraction with
$\nu_\Sigma$ induces a complex-linear isomorphism
$T^{1,0}\Sigma
\to
T^{*0,1}\Sigma,\ 
X\mapsto \iota_X\nu_\Sigma$, we obtain
\begin{align*}
W_{(t,\mathbf q)}
& \cong
T_{\mathbf q}^{*1,0}Q
\otimes_{\IC}
T_t^{*0,1}\Sigma \\
& \cong
T_{\mathbf q}^{*1,0}Q
\otimes_{\IC}
T_t^{1,0}\Sigma\\
& \cong
\operatorname{Hom}_{\IC}
\left(
T_{\mathbf q}^{1,0}Q,
T_t^{1,0}\Sigma
\right).
\end{align*}
These identifications vary smoothly with $(t,\mathbf q)$ and therefore give the claimed bundle isomorphism.
\end{proof}

\begin{remark}
For every $t\in\Sigma$, the fiber
\[
W_t:=(\sigma^C)^{-1}(t)
=
W|_{\{t\}\times Q}
\]
is a complex vector bundle over $Q$ with
\[
W_t\cong T^{*1,0}Q\otimes_{\IC}T_t^{1,0}\Sigma.
\]
Thus, a choice of unit vector $v\in T_t^{1,0}\Sigma$ induces an
identification
\[
W_t\cong T^{*1,0}Q.
\]
If $v$ is replaced by $e^{i\theta}v$, the corresponding identification
changes by the fiberwise circle action
$\eta \mapsto e^{-i\theta}\eta $
on $T^{*1,0}Q$.

Also, for each $t$, the zero section of $W_t\to Q$ is canonically identified
with $Q$. As $t$ varies, these zero sections fit together to give the
distinguished zero section
\[
\iota_0:Y=\Sigma\times Q\longrightarrow W
\]
of the vector bundle $\kappa_W:W\to Y$.
These observations will be useful below when constructing fiberwise
hyperk\"ahler structures near $\iota_0(Y)$.
\end{remark}

\begin{remark}
For $\Sigma=\mathbb T^2$, we have
\[
T^{1,0}T^2\cong \mathbb T^2\times\IC.
\]
Therefore
\[
W
\cong
\pr_Q^*T^{*1,0}Q
\cong
\mathbb T^2\times T^{*1,0}Q,
\]
recovering the CRPS model used in \cite{AB26,BF24}.
\end{remark}

\begin{definition}
    A $\mathrm{complex\ regularized\ Hamiltonian\ (CRH)\ section}$ is defined to be a section $h:W\to \Lambda^C(Y)$ of the bundle $\mu^C:\Lambda^C(Y)\to W$.
\end{definition}

Since $Y=\Sigma\times Q$ is a product, the splitting
$TY=T\Sigma\oplus TQ$
induces a canonical splitting
\[
\Lambda^C(Y)
\cong
W\oplus \pi^*\Lambda^2T^*\Sigma.
\]
In particular, the canonical projection $\mu^C:\Lambda^C(Y)\to W$
is an affine real line bundle which comes
with a distinguished zero section
\[
h_0:W\to\Lambda^C(Y),
\qquad
h_0(P)=(P,0).
\]
Equivalently, $h_0$ associates to a class $P\in W$ its unique representative
whose purely horizontal $2$-form component vanishes.
Moreover, every CRH-section $h:W\to\Lambda^C(Y)$
can be written uniquely in the form
\[
h=h_H:=h_0-H\nu_\Sigma
\]
for a smooth function $H:W\to\IR$, called the \textit{Hamiltonian} associated with the CRH-section $h_H$.
With respect to the above splitting,
\[
h_H(w)=\bigl(w,-H(w)\nu_\Sigma\bigr).
\]

\begin{remark}
In local holomorphic coordinates,
$\nu_\Sigma=\rho(t)\,\mathrm dt_1\wedge\mathrm dt_2,$ for some function $\rho$. Then, $h_H$ is locally given by
\[
p=-\rho(t)H.
\]
Thus, if one writes $h$ locally in the form
$p=-H_{\loc}$,
the local Hamiltonian and the globally defined Hamiltonian are related by $H_{\loc}=\rho H.$
\end{remark}

For a CRH-section $h=h_H$, set
\[
\Theta^h:=h^*\Theta,
\qquad
\Omega^h:=h^*\Omega=\mathrm d\Theta^h.
\]
In the above local coordinates one obtains
\begin{align*}
\Theta^h
={}&
-H_{\loc}\,\mathrm dt_1\wedge\mathrm dt_2
+\bigl(
\mathbf p_1\,\mathrm d\mathbf q_1
+\mathbf p_2\,\mathrm d\mathbf q_2
\bigr)\wedge\mathrm dt_2
\\
&-
\bigl(
\mathbf p_1\,\mathrm d\mathbf q_2
-\mathbf p_2\,\mathrm d\mathbf q_1
\bigr)\wedge\mathrm dt_1,
\end{align*}
and
\begin{align*}
\Omega^h
={}&
-\mathrm dH_{\loc}\wedge\mathrm dt_1\wedge\mathrm dt_2
\\
&+
\bigl(
\mathrm d\mathbf p_1\wedge\mathrm d\mathbf q_1
+\mathrm d\mathbf p_2\wedge\mathrm d\mathbf q_2
\bigr)\wedge\mathrm dt_2
\\
&-
\bigl(
\mathrm d\mathbf p_1\wedge\mathrm d\mathbf q_2
-\mathrm d\mathbf p_2\wedge\mathrm d\mathbf q_1
\bigr)\wedge\mathrm dt_1.
\end{align*}

\begin{definition}
Let $h=h_H$ be a CRH-section. A section $Z\in\Gamma(\sigma^C)$
is called a $\mathrm{solution\ of}$ $h$ if
\begin{equation}
Z^*\bigl(\iota_X\Omega^h\bigr)=0, \quad \forall X \in \Gamma(V^C).
\label{eq:solutionfofh}
\end{equation}
\end{definition}

Writing locally $Z(t_1,t_2)
=
\bigl(
t_1,t_2,
\mathbf q_1,\mathbf q_2,
\mathbf p_1,\mathbf p_2
\bigr),$ one sees that \eqref{eq:solutionfofh} is equivalent to the CRMS Hamilton equations
\begin{eqnarray}
\left\{
\begin{aligned}
\del_{\mathbf q_1}H_{\loc}
&=
-\del_1\mathbf p_1+\del_2\mathbf p_2,
\\
\del_{\mathbf q_2}H_{\loc}
&=
-\del_1\mathbf p_2-\del_2\mathbf p_1,
\\
\del_{\mathbf p_1}H_{\loc}
&=
\del_1\mathbf q_1+\del_2\mathbf q_2,
\\
\del_{\mathbf p_2}H_{\loc}
&=
\del_1\mathbf q_2-\del_2\mathbf q_1.
\end{aligned}
\right.
\label{eq:coordinatesolutionfofh}
\end{eqnarray}

The identification in Proposition~\ref{prop:identification} allows us to equip \(W\)
with the Hermitian metric induced by \(g_\Sigma\) and \(g_Q\).
With slight abuse of notation, we denote by \(|\cdot|\) both the corresponding fiber and dual norm. 

\begin{definition}
\label{def:kinetichamiltonian}
We define the \emph{kinetic Hamiltonian} by
\[
H_{\mathrm{kin}}:W\to\IR,
\qquad
H_{\mathrm{kin}}(w):=\frac12|w|^2,
\]
and denote the corresponding Hamiltonian section by
\[
h_{\mathrm{kin}}
:=
h_0-H_{\mathrm{kin}}\nu_\Sigma.
\]    
\end{definition}

As shown [BF25, Example~2.3], in local coordinates the kinetic Hamiltonian is given by $\frac12 |\mathbf p|^2$; in particular, the two-form $\frac12 |\mathbf p|^2 dt_1\wedge dt_2$ is independent of the chosen local coordinates. It follows that the corresponding global kinetic Hamiltonian is given by 
$$H_{\rm kin}=\rho^{-1}\cdot\frac12 |\mathbf p|^2=\frac12 |\mathbf P|^2,$$ 
where $\mathbf P$ denotes the normalized momentum coordinates
\[
\mathbf P_1:=\rho^{-\frac12}\mathbf p_1,
\qquad
\mathbf P_2:=\rho^{-\frac12}\mathbf p_2,
\qquad
\mathbf P:=\mathbf P_1-i\mathbf P_2.
\]

\begin{remark}\label{rem:conformal}
If \(g'_\Sigma=e^{2f}g_\Sigma\), then
\[
  \nu'_\Sigma=e^{2f}\nu_\Sigma,
  \qquad
  H'_{\mathrm{kin}}=e^{-2f}H_{\mathrm{kin}}.
\]
Thus, \(h_{\mathrm{kin}}\) is unchanged.
More generally, setting \(F'=e^{-2f}F\) gives
\[
  h_0-(H'_{\mathrm{kin}}+F')\nu'_\Sigma
  =h_0-(H_{\mathrm{kin}}+F)\nu_\Sigma.
\]
Hence, \(h\) and the corresponding Hamilton equations are unchanged.
\end{remark}

For a smooth map $ q:\Sigma\to Q$, let
\[
\partial  q
:=
\frac12
\left(
\mathrm dq-\mathfrak i\circ\mathrm dq\circ j
\right)
\in
\operatorname{Hom}_{\IC}
\left(
T^{1,0}\Sigma,T^{1,0}Q
\right)
\]
be the complex-linear part of its differential, and denote by
$(\,\cdot\,)^\dagger$ the Hermitian adjoint with respect to
$g_\Sigma$ and $g_Q$.

\begin{proposition}
Let $(Q,\mathfrak i,g_Q)$ be K\"ahler. A section
$Z\in\Gamma(\sigma^C)$
is a solution of $h_{\mathrm{kin}}$ if and only if its projection
\[
q:=
\pr_Q\circ\kappa_W\circ Z:
\Sigma\longrightarrow Q
\]
is harmonic and the momentum component of $Z$ is 
\( P=(2\partial q)^\dagger\).
\label{prop:harmonic}
\end{proposition}

\begin{proof}
The statement is local. Write
\[
Z(t_1,t_2)
=
\bigl(
t_1,t_2,
\mathbf q_1,\mathbf q_2,
\mathbf p_1,\mathbf p_2
\bigr).
\]
The last two equations in the local CRMS Hamilton equations above
determine the momentum variables uniquely in terms of the first derivatives
of $\mathbf q$. Recalling that
$
\mathbf p_\alpha=\sqrt{\rho}\,\mathbf P_\alpha,
\ \alpha=1,2,$
one readily checks that the corresponding intrinsic momentum
$\mathbf P=\mathbf P_1-i\mathbf P_2$ satisfies
\[
\mathbf P=(2\partial\mathbf q)^\dagger.
\]
Substituting the expressions for $\mathbf p_1$ and $\mathbf p_2$ into
the first two equations gives the second-order equation
\[
\tau(\mathbf q)=0,
\]
where
$
\tau(\mathbf q):=\operatorname{tr}_{g_\Sigma}\nabla \mathrm d\mathbf q$
is the tension field of $\mathbf q$.
Indeed, in holomorphic normal coordinates on $Q$ the resulting expression
is the usual harmonic map equation, while in arbitrary coordinates the
corresponding Christoffel terms combine into the tension field. The
K\"ahler condition
\[
\nabla^{g_Q}\mathfrak i=0
\]
ensures that the complex decomposition used above is preserved by the
Levi--Civita connection.
For $\Sigma=\mathbb T^2$, the same computation is carried out explicitly
in [AB26] in the CRPS setting.
\end{proof}

The next important example is taken from ([BF25], Example~2.3).
\begin{proposition}
Let $Q=(Q,i,g_Q)$ be the standard $2n$-torus $\mathbb{T}^{2n}$, equipped with its standard complex structure and its standard flat Euclidean metric. In addition, assume that the Hamiltonian $H:W\to\IR$ is of the form $H=H_{\mathrm{kin}}+V$ with a potential $V:\mathbb T^{2n}\to\IR$. A section
$Z\in\Gamma(\sigma^C)$
is a solution of $h=h_0-H\nu_\Sigma$ if and only if its projection \(q:=\pr_Q\circ\kappa_W\circ Z\) solves the non-linear Laplace equation $$-\Delta_\Sigma q=\nabla V(q),$$ where
$\Delta_\Sigma=\rho^{-1}(\partial_1^2+\partial_2^2)$ is the Laplace--Beltrami operator, and the momentum component of $Z$ is $P=(2\partial q)^\dagger$.\end{proposition}


\subsection{Hamiltonian action and pseudo Fueter-sections}

\label{subsec:action}

Solutions of a CRH-section $h$ admit a variational characterization as critical points of the \textit{multisymplectic Hamiltonian action} 
\begin{equation}
\mathbb A_h:\Gamma(\sigma^C)\to\IR,
\qquad
\mathbb A_h(Z):=\int_\Sigma Z^*\Theta^h.
\label{eq:Hamiltonianaction}
\end{equation}

\begin{lemma}
Let $h$ be a CRH-section. Then $Z\in \Gamma(\sigma^C)$ is a solution of $h$ if and only if $Z\in \Crit(\mathbb A_h)$. 
\end{lemma}

\begin{proof}
Fix $
\xi\in T_Z\Gamma(\sigma^C) = \Gamma(Z^*V^C).$ and 
choose a variation $Z_r$ through sections of $\sigma^C$ such that
\[
Z_0=Z,
\qquad
\left.\frac{\mathrm d}{\mathrm dr}\right|_{r=0}Z_r=\xi.
\]
By Cartan's formula and Stokes' theorem, since $\Sigma$ is closed, we have
\begin{align*}
\left.\frac{\mathrm d}{\mathrm dr}\right|_{r=0}\mathbb A_h(Z_r)
&=
\int_\Sigma
Z^*\bigl(\mathcal L_\xi\Theta^h\bigr)
\\
&=
\int_\Sigma
Z^*\bigl(
\iota_\xi\mathrm d\Theta^h
+
\mathrm d(\iota_\xi\Theta^h)
\bigr)
\\
&=
\int_\Sigma
Z^*(\iota_\xi\Omega^h).
\end{align*}
Therefore
\[
\mathrm d\mathbb A_h(Z)[\xi]
=
\int_\Sigma Z^*(\iota_\xi\Omega^h),
\]
and the claim follows.
\end{proof}

We now show that perturbed pseudo-Fueter sections arise naturally as negative $L^2$-gradient flow lines of the multisymplectic Hamiltonian action $\mathbb A_h$ for a vertical metric compatible with the CRMS form.
Thus, let $\Omega^{h_0}$ be the CRMS form associated with the distinguished
section $h_0$. For $w\in W_t$ and $u\in T_t\Sigma$, define a two-form
on $V^C_w$ by
\[
 \omega_u(\xi,\eta)=\Omega^{h_0}(\widehat u,\xi,\eta),
 \qquad \xi,\eta\in V^C_w,
\]
where $\widehat u\in T_wW$ is any lift of $u$. This definition is
independent of the lift because $\Omega^{h_0}$ vanishes on three
vertical vectors.

By Proposition~7.1 of \cite{BF26}, there exist a vertical
metric $g$ and a real-linear bundle map
\[
 \mathfrak J:(\sigma^C)^*T\Sigma\longrightarrow\operatorname{End}(V^C)
\]
such that
\[
 \omega_u(\xi,\eta)=g(\xi,\mathfrak J(u)\eta),\qquad
 \mathfrak J(u)^2=-|u|^2_{g_\Sigma}\operatorname{Id},\qquad
 \mathfrak J(ju)=I\mathfrak J(u).
\]
Note that the axioms imply that $\mathfrak J(u)I = -I\mathfrak J(u)$.

Use the identification of Proposition~2.1 to lift paths in $\Sigma$
by keeping $\mathbf q\in Q$ fixed and parallel transporting the
$T^{1,0}\Sigma$ factor with the Levi--Civita connection of $g_\Sigma$.
Write $\nabla_u Z$ for the vertical part of $\mathrm dZ(u)$ in this splitting.
For a local oriented orthonormal frame $(e,je)$, set
\[
 \mathfrak J_\nabla Z
 :=\mathfrak J(e)\bigl(-I\nabla_e Z-\nabla_{je}Z\bigr)
 =\mathfrak J(je)\nabla_e Z-\mathfrak J(e)\nabla_{je}Z.
\]
With the
chosen connection, $\Omega^{h_0}(\xi,e^{\rm hor},(je)^{\rm hor})=0$
for vertical $\xi$. Indeed, in conformal normal coordinates at the base
point, the connection coefficients and the first derivatives of the
conformal factor vanish there, and the assertion follows from the local
formula for $\Omega^{h_0}$.

Now let $h=h_H$ be a CRH-section and denote its multisymplectic
Hamiltonian action by $\mathbb A_h$. Since
\[
 \Omega^h=\Omega^{h_0}-\mathrm dH\wedge(\sigma^C)^*\nu_\Sigma,
\]
the two forms agree on any triple containing two vertical vectors.
On a vertical vector $\xi$ and the horizontal lifts of $(e,je)$,
the same identity gives
\[
 \Omega^h(\xi,e^{\rm hor},(je)^{\rm hor})=-\mathrm dH(\xi).
\]
Expanding the first variation of $\mathbb A_h$ in this frame therefore gives
\begin{align*}
 \mathrm d\mathbb A_h(Z)[\xi]
 &=\int_\Sigma \Omega^h(\xi,\mathrm dZ(e),\mathrm dZ(je))\,\nu_\Sigma\\
 &=\int_\Sigma g\bigl(\xi,\mathfrak J_\nabla Z-\nabla^V H(Z)\bigr)\,\nu_\Sigma.
\end{align*}
Here $g(\nabla^V H,\xi)=\mathrm dH(\xi)$ for vertical $\xi$.
Thus a section $Z$ of 
\begin{equation}
\widetilde W := \operatorname{pr}_\Sigma^*W
\label{eq:widetildeW}
\end{equation}
over
$M=\mathbb R\times\Sigma$ is a negative $L^2$-gradient flow line precisely when
\begin{equation}
 \partial_s Z+\mathfrak J_\nabla Z=\nabla^V H(Z).
\label{eq:gradientflow}
\end{equation}
Now, give $M$ the product
metric and extend the connection trivially in the $s$-direction. On
the pulled-back vertical bundle put
$$\mathcal I(a\partial_s+u)=aI-\mathfrak J(u).$$
The quaternionic relations give $\mathcal I(v)^2=-|v|^2\operatorname{Id}$.
Multiplying \eqref{eq:gradientflow} by $I$ now yields
\begin{equation}
 \sum_{\alpha=1}^3\mathcal I(v_\alpha)\nabla_{v_\alpha}Z
       = I\nabla^V H(Z)
\label{eq:pseudoFueter}
\end{equation}
in any local oriented orthonormal frame $(v_1,v_2,v_3)$ of $TM$.
The sum is a metric contraction and hence defines a global operator.
Equation~\eqref{eq:pseudoFueter} extends the perturbed Fueter equation
considered by Walpuski~\cite{Wal17} to the setting in which the family
$\mathfrak I$ of vertical almost complex structures need not arise from
a hyperk\"ahler structure on each fiber. Accordingly, we call its
solutions \emph{perturbed pseudo-Fueter sections}.
To our knowledge, a compactness theorem comparable to Walpuski's is
still open in this generality. In Section \ref{sec:3}  we therefore ask
under what conditions the CRMS-compatible data can be chosen so that
$\mathfrak I$ determines a hyperk\"ahler structure on each fiber, thus placing Equation \eqref{eq:pseudoFueter}
in the geometric setting of Walpuski's compactness theory.


\subsection{Topology of $C^0(\Sigma,\mathbb T^{2n})$ and harmonic representatives}

\label{subsec:harmonic}

We collect some elementary facts about the topology of the mapping
space
\[
C^0(\Sigma,\mathbb T^{2n}),
\qquad
\mathbb T^{2n}=\IR^{2n}/\IZ^{2n},
\]
and its harmonic representatives. Since $\mathbb T^{2n}$ is an
Eilenberg--MacLane space $K(\IZ^{2n},1)$, see
\cite[Section~1.B]{Hatcher02}, there is a natural identification
\[
[\Sigma,\mathbb T^{2n}]
\cong
H^1(\Sigma;\IZ^{2n}).
\]
In particular, if $\Sigma$ has genus
$g$, then
\[
\pi_0 C^0(\Sigma,\mathbb T^{2n})
\cong
\IZ^{4ng}.
\]
For every $A\in H^1(\Sigma;\IZ^{2n})$ we denote by
\[
\mathcal C_A
:=
C^0_A(\Sigma,\mathbb T^{2n})
\]
the component corresponding to $A$. By \cite{EellsSampson64}, each 
$\mathcal C_A$ contains a harmonic map. For the flat torus, we can
describe all such maps explicitly. Fix $t_0\in\Sigma$, and let
$\alpha_A$ be the unique harmonic representative of the image of $A$
in $H^1(\Sigma;\IR^{2n})$.
 Since $\alpha_A$ has
integral periods, the formula
\begin{equation}
 \mathbf q_A(t):=\left[\int_{t_0}^t\alpha_A\right]
\label{eq:qA}
\end{equation}
defines a map $\mathbf q_A:\Sigma\to\mathbb T^{2n}$ with
$\mathbf q_A(t_0)=0$ and $\mathrm d\mathbf q_A=\alpha_A$.
For the flat metric on the torus, a map is harmonic precisely when
its differential is a harmonic $\IR^{2n}$-valued one-form.
By uniqueness of the harmonic representative, we obtain
\[
 \mathcal H_A
 :=\{\mathbf q_A+c\mid c\in\mathbb T^{2n}\}
 \cong\mathbb T^{2n}.
\]

Every $\mathbf q\in\mathcal C_A$ has a unique decomposition
\[
 \mathbf q=\mathbf q_A+c+[u],\qquad
 c=\mathbf q(t_0),\qquad u(t_0)=0,
\]
where $u:\Sigma\to\IR^{2n}$ is the based lift of the null-homotopic
map $\mathbf q-\mathbf q_A-c$. This decomposition identifies
$\mathcal C_A$ homeomorphically with
$\mathbb T^{2n}\times C^0_*(\Sigma,\IR^{2n})$, where the second factor
consists of maps vanishing at $t_0$. Contracting this factor by
$u\mapsto(1-s)u$ gives a strong deformation retraction of $\mathcal C_A$
onto $\mathcal H_A$. In particular, $\mathcal C_A$ has the same
cuplength as $\mathbb T^{2n}$ over any coefficient field.
We next record what this decomposition gives for the kinetic action.
For a smooth map $\mathbf q\in\mathcal C_A$, set
$P_{\mathbf q}:=(2\partial\mathbf q)^\dagger$.
Evaluating the tautological term on a section $Z=(\mathbf q,P)$
and completing the square in $P$ gives
\[
 \mathbb A_{h_{\rm kin}}(\mathbf q,P)
 =\int_\Sigma
   \left(\langle P,P_{\mathbf q}\rangle-\tfrac12|P|^2\right)\nu_\Sigma
 =\tfrac12\|P_{\mathbf q}\|_{L^2}^2
  -\tfrac12\|P-P_{\mathbf q}\|_{L^2}^2.
\]
Let $$E(\mathbf q):=\tfrac12\int_\Sigma|\mathrm d\mathbf q|^2\,\nu_\Sigma$$
denote the Dirichlet energy.
With the convention $\omega_Q(v,w)=g_Q(iv,w)$, the first term is
\[
 \tfrac12\|P_{\mathbf q}\|_{L^2}^2
 = E(\mathbf q)+\int_\Sigma\mathbf q^*\omega_Q.
\]
The integral depends only on $A$. Moreover,
$\mathrm d\mathbf q=\alpha_A+\mathrm du$ is an $L^2$-orthogonal
decomposition, so that
$$E(\mathbf q)=E(\mathbf q_A)+\tfrac12\|\mathrm du\|_{L^2}^2.$$
Writing $a_A:=\mathbb A_{h_{\rm kin}}(\mathbf q_A,P_{\mathbf q_A})$,
we obtain
\[
 \mathbb A_{h_{\rm kin}}(\mathbf q,P)
 =a_A+\tfrac12\|\mathrm du\|_{L^2}^2
     -\tfrac12\|P-P_{\mathbf q}\|_{L^2}^2.
\]
By Proposition~\ref{prop:harmonic}, the critical points of $\mathbb A_{h_{\rm kin}}$
whose projection lies in $\mathcal C_A$ are precisely the sections
\begin{equation}
 Z_c=(\mathbf q_A+c,P_{\mathbf q_A+c}),\qquad c\in\mathbb T^{2n}.
\label{eq:Zc}
\end{equation}
The preceding identity gives $\mathbb A_{h_{\rm kin}}(Z_c)=a_A$
for every $c\in\mathbb T^{2n}$.

\section{Hyperk\"ahler refinements of the CRMS formalism}

\label{sec:3}

In Section~\ref{subsec:action} we expressed the negative $L^2$-gradient equation of  $\mathbb A_h$ with respect to a compatible structure $(g,\mathfrak J)$ as a perturbed pseudo-Fueter equation. We now ask
whether $(g,\mathfrak J)$ can be chosen so that the
quaternionic structures on each fiber are parallel for the Levi--Civita
connection. For a real-analytic K\"ahler target, the Feix--Kaledin
construction \cite{Fei01,Kal99b} gives such a choice near the zero section.

\begin{lemma}
Let $(Q,i,g_Q)$ be a closed real-analytic K\"ahler manifold. On a
neighborhood $\mathcal U$ of $\iota_0(Y)$ in $W$, one can choose a vertical
metric $g$ and a bundle map $\mathfrak J$ satisfying the compatibility
conditions of Section~2.2 so that the following holds. Fix $t\in\Sigma$
and a unit vector $e\in T_t\Sigma$. Write $\mathcal U_t=\mathcal U\cap W_t$,
$g_t=g|_{T\mathcal U_t}$, $J_e=\mathfrak J(e)$ and $K_e=\mathfrak J(je)=IJ_e$.
Then
\[
 \nabla^{g_t}I=\nabla^{g_t}J_e=\nabla^{g_t}K_e=0
 \qquad\text{on } \ \mathcal U_t.
\]
In particular, $(g_t,I,J_e,K_e)$ is a hyperk\"ahler structure on $\mathcal U_t$.
\label{lem:hkdata}
\end{lemma}

\begin{proof}
By Proposition~2.1 and Remark~2.2, a local unitary frame of
$T^{1,0}\Sigma$ identifies the fibers $W_t$ with $T^{*1,0}Q$.
Transport the Feix--Kaledin metric  from a $U(1)$-invariant neighborhood
of the zero section in $T^{*1,0}Q$ to these fibers. A change of unitary
frame acts by a fiberwise circle rotation on $T^{*1,0}Q$. Since these
rotations are isometries, the local domains and metrics glue to a
neighborhood $\mathcal U$ and a vertical metric $g$ on $\mathcal U$.
For $u\in T_t\Sigma$, define $\mathfrak J(u)$ by
\[
 g_t(\xi,\mathfrak J(u)\eta)=\omega_u(\xi,\eta).
\]
To identify these endomorphisms, take an oriented orthonormal frame
$(e,je)$ at $t$ and use the corresponding cotangent trivialization.
With $\lambda_{\rm can}$ the holomorphic tautological one-form and
$\Psi=\mathrm d\lambda_{\rm can}$, the local formula for
$\Omega^{h_0}$ gives
\[
 \omega_e=-\operatorname{Im}\Psi,\qquad
 \omega_{je}=\operatorname{Re}\Psi .
\]
Indeed, in the dual coframe $(e^1,e^2)$, the mixed tautological form
at $t$ reads
$\operatorname{Re}\lambda_{\rm can}\wedge e^2
 -\operatorname{Im}\lambda_{\rm can}\wedge e^1$.
Only its vertical differential contributes to $\omega_u$.
The Feix--Kaledin metric has distinguished complex structure $I$
and canonical holomorphic symplectic form $\Psi$. Hence the two real
forms above give orthogonal complex structures for $g_t$, and both
forms are parallel along $\mathcal U_t$. It follows that $J_e$ and $K_e$ are
parallel, as is $I$. The identity
$\omega_{je}(\xi,\eta)=-\omega_e(\xi,I\eta)$ gives $K_e=IJ_e$.
Real linearity in $u$ now gives the compatibility identities of
Section~2.2 for every $u\in T_t\Sigma$.
\end{proof}

With this choice of compatible data, Equation~\eqref{eq:pseudoFueter}
on $\mathcal U$ falls within the geometric framework of  \cite{Wal17}. To apply Walpuski's compactness
theory, however, one still needs a priori
estimates ensuring that the images of the considered sections stay
in a fixed compact subset of $\mathcal U$.

\begin{corollary}[Flat tori]
Let $Q=\mathbb T^{2n}$
with its flat K\"ahler metric. Then the neighborhood $\mathcal U$ in the
previous lemma can be taken to be all of $W$.
Indeed, the Feix--Kaledin metric on
$T^{*1,0}\mathbb T^{2n}$
is the standard flat hyperk\"ahler metric and is defined on the whole
cotangent bundle.
\end{corollary}

We next consider Hermitian locally symmetric targets. In this case the
Feix--Kaledin metric agrees, on their common domain, with the explicit
Biquard--Gauduchon hyperk\"ahler metric \cite{BG97}. Using $g_Q$ to identify the
cotangent and tangent bundles, the latter can be described explicitly in
terms of the curvature tensor of $g_Q$.
If $Q$ is locally modeled on a Hermitian symmetric space of compact type,
the Biquard--Gauduchon metric is defined on the whole cotangent bundle.
If $Q$ is locally modeled on a Hermitian symmetric space of noncompact
type, define
\[
\mathcal V_{\mathrm{BG}}
:=
\left\{
(q,v)\in TQ
\;\middle|\;
\operatorname{spec}
\bigl(
\mathfrak i R_{\mathfrak i v,v}
\bigr)
\subset(-1,1)
\right\},
\]
where $R$ denotes the curvature tensor of $g_Q$. Via the metric
identification
we use the same notation for the corresponding domain in
$T^{*1,0}Q$.

\begin{corollary}[Hermitian locally symmetric targets]
Let $(Q,\mathfrak i,g_Q)$ be Hermitian locally symmetric.

\begin{enumerate}
\item
If $Q$ is of compact type, the construction in Lemma \ref{lem:hkdata} extends to all of $W$.

\item
If $Q$ is of noncompact type, the neighborhood $\mathcal U$ in
Lemma~\ref{lem:hkdata} can be taken to be the domain
$\mathcal U_{\mathrm{BG}}\subset W$
corresponding to
$\mathcal V_{\mathrm{BG}}\subset T^{*1,0}Q$
under the local unitary trivializations described above.
\end{enumerate}
\end{corollary}


\section{Componentwise cup-length estimates}

\label{sec:Arnold}


\subsection{Statement of the theorem} \label{sebsec:statement} As recalled in Section~2.3, the harmonic representatives in each class
\(A \in [\Sigma,\mathbb{T}^{2n}]\) form a torus \(\mathcal{H}_A\)
onto which the connected component $\mathcal{C}_A$ of $C^0(\Sigma,\mathbb T^{2n})$ determined by $A$ deformation retracts. Their lifts are precisely the critical points of $\mathbb A_{h_{\text{kin}}}$ in the connected component of $\Gamma(\sigma^C)$ corresponding to $A$. Recall that every continuous section $Z$ of $\sigma^C$ determines a map
\[
  q_Z:=\operatorname{pr}_Q\circ\kappa_W\circ Z:
  \Sigma\longrightarrow\mathbb T^{2n},
\]
where $\kappa_W$ is the
CRMS bundle projection.
In what follows, with a slight abuse of terminology, we say that $Z$
belongs to $\mathcal C_A$ if $q_Z$ belongs to
$\mathcal C_A$.
The following theorem gives a lower bound for the number of critical
points of $\mathbb A_h$ in each component $\mathcal C_A$, for $h=h_0-H\nu_\Sigma$, with $H$ a \(C^2\)-bounded perturbation of $H_{\text{kin}}$, thus extending \cite[Theorem 7.2]{BF24} to arbitrary closed
Riemann surfaces and arbitrary homotopy classes.

\begin{theorem}
    Let $(Q,i,g_Q)=(\mathbb T^{2n},i,g_0)$ be the standard $2n$-torus, let $(\Sigma,j)$ be a closed Riemann surface, and let $\sigma^C:(W,I)\to (\Sigma,j)$ be the corresponding holomorphic bundle defined in \eqref{eq:holomorphicbundle}, where $W$ is the CRMS-bundle given in \eqref{eq:CRMSbundle}. 
    Assume that 
    $$H:W\to\IR,\quad H=H_{\mathrm{kin}}+F,$$
    where $H_{\mathrm{kin}}$ is the kinetic Hamiltonian of Definition \ref{def:kinetichamiltonian} and $F$ is smooth and $C^2$-bounded. Then, for every homotopy class $A\in [\Sigma,\mathbb{T}^{2n}]$,  the CRH-section
$h=h_0-H\nu_\Sigma$ admits at least
$\mathrm{cl}(\mathbb T^{2n})+1$ distinct solutions
$Z\in\Gamma(\sigma^C)$ belonging to the component
$\mathcal C_A$.
    \label{thm:mainsection4}
\end{theorem}

To prove Theorem~\ref{thm:mainsection4}, we adapt the argument
of \cite{BF24}, which itself relies on the classical approach to cuplength estimates in \cite{AH16}, to the CRMS framework of the present paper.
This requires several modifications. 

The first concerns the
geometry of the domain: on an arbitrary closed Riemann surface,
the momentum takes values in a bundle that need not be trivial.
To describe it, recall that the parallel frame of
\(T\mathbb T^{2n}\) identifies
\(T^{1,0}\mathbb T^{2n}\cong\mathbb T^{2n}\times\IC^n\).
Proposition~2.1 therefore gives
\(W\cong\pr_\Sigma^*\mathcal V\), where
\begin{equation}
  \mathcal V
  :=\operatorname{Hom}_{\IC}
    \bigl(\Sigma\times\IC^n,T^{1,0}\Sigma\bigr)
  \cong\bigl(T^{1,0}\Sigma\bigr)^{\oplus n}
  \longrightarrow\Sigma.
\label{eq:bundleV}
\end{equation}
Thus the momentum \(P\) of a section \(Z=(\mathbf q,P)\) of
\(\sigma^C\) is a section of \(\mathcal V\).
We equip \(\mathcal V\) with the Hermitian metric and connection
induced by \(g_\Sigma\), and take covariant derivatives of \(P\)
with respect to this connection. The curvature of this connection contributes a term involving \(K_\Sigma\)
to the Bochner identity of pseudo-Fueter trajectories. 
 Thus, even though the target is flat,
the maximum principle used in \cite{BF24} need not yield
the required \(C^0\)-bounds.
For critical points, Hamilton
equations give a more direct argument: the action controls the
\(L^2\)-norm of $P$, and a first-order elliptic equation
on \(\Sigma\) upgrades this to a \(C^0\)-bound.

The second modification concerns the choice of reference solutions.
In the trivial homotopy class, the kinetic action has as its critical
manifold the constant maps with zero momentum, all of action zero.
For general \(A\), the reference solutions are the lifts of
the harmonic maps \(q_A+c\), \(c\in\mathbb{T}^{2n}\), and their
common kinetic action is \(a_A\). The reference family is therefore
still a torus, but its action level can depend on \(A\) and
must be retained in the action and energy estimates.


\subsection{$C^0$-bounds for critical points} \label{subsec:C0boundscriticalpoints}
Let $\textrm{Crit}^{\leq a}(\mathbb{A}_h)$ denote the set of solutions $Z\in\Gamma(\sigma^C)$ with multisymplectic Hamiltonian action $\mathbb{A}_h(Z)\leq a$ for some $a\in\IR$. 

\begin{lemma} In the setting of Theorem~4.1, for every \(a \in \mathbb{R}\) there
exists a constant $
  C=C\bigl(a,\|F\|_{C^1}\bigr)>0$ such that every
\(Z = (q,P) \in \operatorname{Crit}^{\leq a}(\mathcal{A}_h)\)
satisfies
\[
    \|P\|_{L^\infty(\Sigma)} \leq C.
\]
\end{lemma}


\begin{proof}
Let $Z\in \text{Crit}^{\leq a}(\mathbb A_h)$. In local coordinates, the action is given by
\[
  \mathbb A_h(Z)
  =
  \int_\Sigma
  \left(
    \mathbf p_1(\partial_1\mathbf q_1+\partial_2\mathbf q_2)
    +\mathbf p_2(\partial_1\mathbf q_2-\partial_2\mathbf q_1)
    -H_{\loc}(Z)
  \right)\,dt_1\wedge dt_2.
\]
Since $H_{\loc}=\frac12|\mathbf p|^2+\rho F$, the last two
equations in \eqref{eq:coordinatesolutionfofh} give
\[
  \partial_1\mathbf q_1+\partial_2\mathbf q_2
  =\mathbf p_1+\rho\partial_{\mathbf p_1}F,
  \qquad
  \partial_1\mathbf q_2-\partial_2\mathbf q_1
  =\mathbf p_2+\rho\partial_{\mathbf p_2}F.
\]
Substituting these identities into the action and using
$\mathbf P_\alpha=\rho^{-1/2}\mathbf p_\alpha$, we obtain
the intrinsic formula
\[
  \mathbb A_h(Z)
  =
  \int_\Sigma
  \left(
    \frac12|P|^2
    +\langle P,\nabla_PF(Z)\rangle
    -F(Z)
  \right)\,\nu_\Sigma,
\]
where $\nabla_PF$ denotes the gradient in the momentum
directions. By Cauchy-Schwarz and the elementary inequality $rs \geq - \frac{r^2}{4}-s^2$, we have  
\[
  \langle P,\nabla_PF(Z)\rangle
  \geq
  -\frac14|P|^2-\|\nabla_PF\|_{L^\infty(W)}^2
\]
and hence 
\[
  \mathbb A_h(Z)
  \geq
  \frac14\|P\|_{L^2(\Sigma)}^2
  -\operatorname{Vol}(\Sigma,g_\Sigma)
   \left(
     \|\nabla_PF\|_{L^\infty(W)}^2
     +\|F\|_{L^\infty(W)}
   \right).
\]
Thus, 
\[
  \|P\|_{L^2(\Sigma)}^2
  \leq
  4a+4\operatorname{Vol}(\Sigma,g_\Sigma)
   \left(
     \|\nabla_PF\|_{L^\infty(W)}^2
     +\|F\|_{L^\infty(W)}
   \right).
\]

To obtain the desired \(C^0\)-bound, we apply elliptic estimates
directly to \(P\), viewed as a section of the bundle
\(\mathcal V\) defined in \eqref{eq:bundleV}.
The first two equations in
\eqref{eq:coordinatesolutionfofh} take the form
\begin{equation}
  \mathcal D P=\nabla_{\mathbf q}F(\cdot,q,P).
\label{eq:mathcalDP}
\end{equation}
Here \(\mathcal D \colon \Gamma(\mathcal V) \to C^\infty(\Sigma,\mathbb{R}^{2n})\)
is a first-order linear differential operator. In the standard
trivialization of \(T\mathbb{T}^{2n}\), its local expression on each
complex component is
\[
  \mathcal D P
  =
  \rho^{-1}
  \begin{pmatrix}
    -\partial_1\mathbf p_1+\partial_2\mathbf p_2\\
    -\partial_1\mathbf p_2-\partial_2\mathbf p_1
  \end{pmatrix},
  \qquad
  \mathbf p_\alpha=\rho^{1/2}\mathbf P_\alpha.
\]
Its principal symbol is invertible at every nonzero
covector, and its coefficients depend only on the fixed
geometric data.
By \eqref{eq:mathcalDP} we have
\[
  |\mathcal D P|
  \leq\|\nabla_{\mathbf q}F\|_{L^\infty(W)},
\]
and then the elliptic estimate
\[
  \|P\|_{W^{1,2}(\Sigma)}
  \leq C_2\left(
       \|\mathcal D P\|_{L^2(\Sigma)}
       +\|P\|_{L^2(\Sigma)}
       \right)
\]
yields that $P$ is uniformly bounded in $W^{1,2}$, hence in $L^p$ for all $p<+\infty$ by the Sobolev embedding. We can therefore apply once again elliptic estimates with $p>2$ fixed to obtain
\[
  \|P\|_{W^{1,p}(\Sigma)}
  \leq C_p\left(
       \|\mathcal D P\|_{L^p(\Sigma)}
       +\|P\|_{L^p(\Sigma)}
       \right).
\]
Therefore, $P$ is uniformly bounded in $W^{1,p}$ and hence also in $C^0.$
Thus the image of $Z\in \text{Crit}^{\leq a}(\mathbb A_h)$ lies in the disk bundle
\[
  \{w\in W:|w|\leq C(a,\|F\|_{C^1})\},
\]
which is compact because its base
$\Sigma\times\mathbb T^{2n}$ is compact.
\end{proof}

Fix \(a\in\IR\). We introduce a cut-off in the momentum variable
so that the Hamiltonian $H$ agrees with \(H_{\mathrm{kin}}\) outside
a compact set while preserving all critical points of action at
most \(a\).
For every \(\sigma>1\), let
\(\chi_\sigma\colon [0,\infty)\to[0,1]\) be a smooth function
such that \(\chi_\sigma\equiv 1\) on \([0,\sigma-1]\) and
\(\chi_\sigma\equiv 0\) on \([\sigma,\infty)\), with
\(\|\chi_\sigma\|_{C^2}\) uniformly bounded in  \(\sigma\).
Set
\[
    F^\sigma := \chi_\sigma(|P|)F,
    \qquad
    H^\sigma := H_{\mathrm{kin}} + F^\sigma,
\]
and denote by \(\mathbb{A}_h^\sigma\) the multisymplectic
Hamiltonian action associated with
\(h^\sigma := h_0 - H^\sigma\nu_\Sigma\).
Since by construction $\|F^\sigma\|_{C^1}\leq c \|F\|_{C^1}$ uniformly in $\sigma$, Lemma~4.2 lemma gives a constant $C>0$ independent of
\(\sigma\) such that every critical point of either \(\mathbb A_h^\sigma\) or $\mathbb A_h$ with action at most \(a\) has image in $\{|P|\leq C\}$.
For \(\sigma>C+1\), \(H^\sigma\) and \(H\)
agree on a neighborhood of $\{|P|\leq C\}$. As an immediate corollary we obtain
\begin{equation}
    \operatorname{Crit}^{\leq a}(\mathbb{A}_h^\sigma)
    =
    \operatorname{Crit}^{\leq a}(\mathbb{A}_h),
\label{eq:criticalpointsequal}
\end{equation}
and the action values are equal. 


\subsection{Proof of Theorem \ref{thm:mainsection4}} \label{subsec:proof}

We prove Theorem~\ref{thm:mainsection4} assuming the compactness, Fredholm,
and transversality results established in Chapters \ref{sec:compactness} and \ref{sec:Fredholm} respectively. We describe the moduli spaces in a fixed homotopy class
and prove the action estimate needed to apply
\eqref{eq:criticalpointsequal}. For the deduction of the cup-length
bound we refer to  \cite[Theorem~7.2]{BF24} as well as \cite{AH16}.

Fix \(A\in[\Sigma,\mathbb T^{2n}]\). Recall from Section~2.3 that
the kinetic critical sections in class \(A\) form a family
\(\{Z_c\}_{c\in\mathbb T^{2n}}\) with common action
\(a_A=\mathbb A_{h_{\mathrm{kin}}}(Z_c)\). We may assume that \(h\)
has only finitely many solutions in class \(A\), since otherwise
the conclusion is immediate. Set
\[
  \kappa := \|F\|_{C^0}\,\mathrm{Vol}(\Sigma,\nu_\Sigma)
\]
and choose \(\sigma>1\) sufficiently large that
\eqref{eq:criticalpointsequal} holds for \(a:= a_A+\kappa\).

Choose a smooth family of
cut-offs \(\beta_r\colon\mathbb R\to[0,1]\), \(r\geq0\), with
\(\beta_0\equiv0\). Writing \(L_r=(2n+1)r\), require that
\(\beta_r\) vanish outside \([-1,L_r+1]\), be nondecreasing on
\([-1,0]\), constant on \([0,L_r]\), and nonincreasing on
\([L_r,L_r+1]\). For \(r\geq1\), require that \(\beta_r=1\)
on \([0,L_r]\). Set
\[
  H_r^\sigma(s,\cdot):=H_{\mathrm{kin}}+\beta_r(s)F^\sigma.
\]

For \(r\geq0\), let \(\mathcal M_A(r)\) be the space of smooth
finite-energy sections that solve the perturbed Fueter
equation \eqref{eq:pseudoFueter}, equivalently the gradient-flow
equation \eqref{eq:gradientflow}, with Hamiltonian
\(H_r^\sigma(s,\cdot)\) and satisfy
\[
  \lim_{s\to\pm\infty} Z(s,\cdot)=Z_{c_\pm},
  \quad c_-,c_+\in \mathbb T^{2n}.
\]

\begin{lemma}\label{lem:action-window}
For every \(r\geq1\), \(Z\in\mathcal M_A(r)\), and
\(s\in[0,L_r]\), we have 
\[
  \bigl|\mathbb A_h^\sigma(Z(s,\cdot))-a_A\bigr|\leq\kappa.
\]
\end{lemma}

\begin{proof}
Write \(Z_s=Z(s,\cdot)\) and let \(\mathbb A(s)\) be the action
of \(Z_s\) for \(H_r^\sigma(s,\cdot)\). Then, $\mathbb A(s)\to a_A$ for $s\to \pm \infty$, and 
\[
  \mathbb A'(s)
  =-\|\partial_s Z_s\|_{L^2(\Sigma)}^2
   -\beta_r'(s)\int_\Sigma F^\sigma(Z_s)\,\nu_\Sigma.
\]
Fix \(s\in[0,L_r]\). Since \(r\geq1\), the cut-off satisfies
\[
  \int_{-\infty}^{s}|\beta_r'(\tau)|\,d\tau
  = \int_s^{+\infty}|\beta_r'(\tau)|\,d\tau = 1.
\]
Using \(\|F^\sigma\|_{C^0}\leq\|F\|_{C^0}\), integration of the
action identity from \(-\infty\) to \(s\) gives
\(\mathbb A(s)\leq a_A+\kappa\), while integration from \(s\)
to \(+\infty\) gives \(\mathbb A(s)\geq a_A-\kappa\).
Since \(\beta_r(s)=1\), we have \(H_r^\sigma(s,\cdot)=H^\sigma\)
and hence \(\mathbb A(s)=\mathbb A_h^\sigma(Z_s)\). The claim follows. 
\end{proof}

Since \(\beta_0\equiv0\) and both asymptotic limits have action
\(a_A\), every trajectory in \(\mathcal M_A(0)\) has zero energy.
Thus \(\mathcal M_A(0)\) consists of the \(s\)-independent sections
\(Z_c\). Fix the base point \(t_0\) used to normalize
\(\mathbf q_A(t_0)=0\), and consider the evaluations
\[
  Z\longmapsto
  \bigl(\pi_Q Z(jr,t_0)\bigr)_{j=1}^{2n}.
\]
At \(r=0\), this map sends \(Z_c\) to \((c,\ldots,c)\), so it is
the diagonal under the identification
\(\mathcal M_A(0)\cong\mathbb T^{2n}\).
The continuation argument in the proof of \cite[Theorem~7.2]{BF24}
therefore yields at least
\(\operatorname{cl}(\mathbb T^{2n})+1=2n+1\) distinct critical
points of \(\mathbb A_h^\sigma\) in class \(A\). These are obtained
as asymptotic limits of trajectories translated by \(jr\),
\(1\leq j\leq 2n\), as \(r\to\infty\). For each fixed
\(s\in\mathbb R\), we have \(s+jr\in[0,L_r]\) for all sufficiently
large \(r\). Lemma~\ref{lem:action-window} therefore bounds the
action along each limiting trajectory, and hence at its ends, by
\[
  a_A-\kappa \leq \mathbb A_h^\sigma \leq a_A+\kappa.
\]
Since \(a=a_A+\kappa\), \eqref{eq:criticalpointsequal} shows that
these are also critical points of \(\mathbb A_h\).


\section{Compactness}

\label{sec:compactness}
In this section we discuss compactness. As a first step, we establish a uniform bound on  
the Floer energy of $Z\in \mathcal M_A(r)$, which we then use in Lemma \ref{lem:Floerbounds} to obtain the necessary $C^0$-bounds. In what follows we set $M:=\IR\times \Sigma$ and endow it with the product metric.

\begin{lemma}
For every $r\geq 0$ and every $Z\in\mathcal M_A(r)$, one has \[ E(Z) := \int_{\mathbb R\times\Sigma} |\partial_s Z|^2 \, \mathrm d \mathrm{vol}_M\le 2\|F^\sigma\|_{\mathrm{Hofer}}, \] where \[ \|F^\sigma\|_{\mathrm{Hofer}} := \int_\Sigma \Bigl( \sup_{P\in W_t}F^\sigma(t,P) - \inf_{P\in W_t}F^\sigma(t,P) \Bigr)\nu_\Sigma . \] 
\label{lem:Floerenergybounds}
\end{lemma} 
\begin{proof} Let \[ h^\sigma_r=h_0-H^\sigma_r\nu_\Sigma, \qquad H^\sigma_r = H_{\mathrm{kin}} +\beta_r(s)F^\sigma; \] 
further let $\mathbb{A}^{\sigma,r}_h$ be the multisymplectic Hamiltonian action of the corresponding $\rho$-dependent CRH section $h^{\sigma}_r$. A Floer section satisfies \[ \partial_s Z + \nabla \mathbb A^{\sigma,r}_h(Z) = 0. \] Therefore \[ E(Z) = \int_{-\infty}^{\infty} \|\partial_s Z\|_{L^2(\Sigma)}^2\,\mathrm ds = - \int_{-\infty}^{\infty} \mathrm d\mathbb A^{\sigma,r}_h(Z) [\partial_s Z] \, \mathrm ds . \] Using the chain rule gives \[ E(Z) = - \int_{-\infty}^{\infty} \frac{\mathrm d}{\mathrm ds} \mathbb A^{\sigma,r}_h(Z(s)) \,\mathrm ds + \int_{-\infty}^{\infty} \frac{\partial}{\partial s} \mathbb A^{\sigma,r}_h(Z(s)) \,\mathrm ds . \] Since \(Z\) converges at both ends to critical points of the kinetic Hamiltonian and the corresponding action values coincide, the boundary term vanishes. Hence \[ E(Z) = - \int_{-\infty}^{\infty} \int_\Sigma \beta_r'(s) F^\sigma(Z(s,t)) \,\nu_\Sigma\, \mathrm ds . \] The function \(\beta_r'\) is supported in \[ [-1,0] \cup [(2n+1)r,(2n+1)r+1] \] and is nonnegative on the first interval and nonpositive on the second. Therefore \[ E(Z) \le \int_\Sigma \left( \sup F^\sigma-\inf F^\sigma \right) \nu_\Sigma \left( \int_{-1}^{0}\beta_r'(s)\,ds + \int_{(2n+1)r}^{(2n+1)r+1} |\beta_r'(s)|\,ds \right). \] Since both integrals are bounded by one by the definition
of the cut-off functions, we obtain \[ E(Z) \le 2 \int_\Sigma \Bigl( \sup_{P\in W_t}F^\sigma(t,P) - \inf_{P\in W_t}F^\sigma(t,P) \Bigr) \nu_\Sigma . \] This proves the claim. \end{proof}

To establish the required $C^0$-bounds, we use the local expression
of the CRMS Floer equation introduced in Section~2.2.
In local coordinates,
write
\[
  g_\Sigma=\rho\,(dt_1^2+dt_2^2),
  \qquad
  H^\sigma_{r,\loc}=\rho H^\sigma_r
  =\frac12|\mathbf p|^2+\rho\beta_r(s)F^\sigma.
\]
Using the standard flat metric on $\mathbb T^{2n}$,
Equation \eqref{eq:gradientflow} takes the form
\begin{equation}\label{eq:coordinateFloer}
\left\{
\begin{aligned}
\rho\partial_s\mathbf q_1
&=
\partial_1\mathbf p_1-\partial_2\mathbf p_2
+\partial_{\mathbf q_1}H^\sigma_{r,\loc},
\\
\rho\partial_s\mathbf q_2
&=
\partial_1\mathbf p_2+\partial_2\mathbf p_1
+\partial_{\mathbf q_2}H^\sigma_{r,\loc},
\\
\partial_s\mathbf p_1
&=
-\partial_1\mathbf q_1-\partial_2\mathbf q_2
+\partial_{\mathbf p_1}H^\sigma_{r,\loc},
\\
\partial_s\mathbf p_2
&=
-\partial_1\mathbf q_2+\partial_2\mathbf q_1
+\partial_{\mathbf p_2}H^\sigma_{r,\loc}.
\end{aligned}
\right.
\end{equation}
The proof of the following lemma distinguishes the case
\(K_\Sigma\geq0\), in which the maximum principle gives the
required bound, from the case \(K_\Sigma<0\), where we instead
combine a mean value inequality with the Floer energy bound,
in the spirit of \cite[Section~7]{AB26}.

\begin{lemma}\label{lem:Floerbounds}
Fix \(A\in [\Sigma, \mathbb T^{2n}]\) and \(\sigma>1\).
There exists a constant \(C>0\), depending only on
\(A\), \(\sigma\), \(F^\sigma\), and the fixed geometric data,
such that every \(Z=(q,P)\in\mathcal M_A(r)\), \(r\geq0\),
satisfies
\[
  |P(s,t)|\leq C
  \qquad\text{for all }(s,t)\in\mathbb R\times\Sigma.
\]
\end{lemma}
\begin{proof} Suppose $|P(s_0,t_0)|>\sigma$ for some $(s_0,t_0)\in \mathbb R\times\Sigma$. Locally around $(s_0,t_0)$, $H^\sigma_r$ coincides with $H_{\text{kin}}$, hence 
\[ \partial_{\mathbf q_1}H^\sigma_{r,\mathrm{loc}} = \partial_{\mathbf q_2}H^\sigma_{r,\mathrm{loc}} =0, \qquad \partial_{\mathbf p_1}H^\sigma_{r,\mathrm{loc}}=\mathbf p_1, \qquad \partial_{\mathbf p_2}H^\sigma_{r,\mathrm{loc}}=\mathbf p_2 . \] The Floer equations become 
\begin{equation}\label{eq:floer-kin}
\begin{aligned}
\rho\,\partial_s \mathbf q_1&=\partial_1\mathbf p_1-\partial_2\mathbf p_2, &\qquad
\partial_s \mathbf p_1&=-\partial_1\mathbf q_1-\partial_2\mathbf q_2+\mathbf p_1,\\
\rho\,\partial_s \mathbf q_2&=\partial_1\mathbf p_2+\partial_2\mathbf p_1, &
\partial_s \mathbf p_2&=-\partial_1\mathbf q_2+\partial_2\mathbf q_1+\mathbf p_2 .
\end{aligned}
\end{equation}
Let \[ \phi= \frac 12 |P|^2= \frac12|\mathbf P|^2 =\frac12(\mathbf P_1^2+\mathbf P_2^2) \] with the normalized momentum coordinates $\mathbf P_{1,2}=\rho^{-\frac12}\mathbf p_{1,2}$. Since the Laplace-Beltrami operator is given by \[ \Delta_\Sigma=\frac1{\rho}(\partial_1^2+\partial_2^2), \] a straightforward differentiation gives \[ (\partial_s^2 - \partial_s + \Delta_\Sigma)\,\phi \geq 2K_{\Sigma}\phi. \]
 Indeed, with $\mathbf p:=\mathbf p_1+i\mathbf p_2$, $\mathbf q:=\mathbf q_1+i\mathbf q_2$, $\partial_t=\frac12(\partial_1-i\partial_2)$, \eqref{eq:floer-kin} reads
\[
  \rho\,\partial_s \mathbf q=2\partial_{\bar t}\mathbf p,\qquad \partial_s \mathbf p=-2\partial_t \mathbf q+\mathbf p,
\]
and eliminating $\mathbf q$ gives
$$\partial_s^2\mathbf p-\partial_s\mathbf p+4\partial_t\big(\rho^{-1}\partial_{\bar t}\mathbf p\big)=0.$$ Fix a point $x_0$ and choose conformal normal coordinates in a neighborhood of $x_0$, so that $\rho=1$, $d\rho=0$ and $\Delta_{\mathrm{flat}}\rho=-2K_\Sigma$ at $x_0$.
At $x_0$, we have $\Delta_\Sigma(\rho^{-1})=2K_\Sigma$ and
$4\partial_t(\rho^{-1}\partial_{\bar t}\mathbf p)=\Delta_{\mathrm{flat}}\mathbf p$, hence
$$  (\partial_s^2-\partial_s+\Delta_\Sigma)\,\phi
  =|\partial_s \mathbf P|^2+|\nabla_\Sigma \mathbf P|^2+2K_\Sigma\,\phi .
$$
Since \(x_0\) is arbitrary, this gives the intrinsic identity 
\begin{equation}\label{eq:bochner-P}
 (\partial_s^2-\partial_s+\Delta_\Sigma)\,\phi
  =|\partial_s P|^2+|\nabla_\Sigma P|^2+2K_\Sigma\,\phi 
  \end{equation}
  on the set $\{|P|>\sigma\}$.

If \(K_\Sigma\geq0\), the maximum principle, together with the
asymptotic conditions, gives
\[
  |P|\leq
  \max\{\sigma,\|P_{\mathbf q_A}\|_{C^0(\Sigma)}\}.
\]

If \(K_\Sigma<0\), the maximum principle no longer applies,
and we follow the strategy of \cite[Section~7]{AB26},
combining a mean value inequality with the Floer energy bound.
In the present setting, the identity
\(H_r^\sigma=H_{\mathrm{kin}}\) on \(\{|P|>\sigma\}\)
allows us to derive the required mean value inequality
by an elementary argument starting from \eqref{eq:bochner-P}. We denote by \(\Delta_M=\partial_s^2+\Delta_\Sigma\) the Laplace-Beltrami operator on $M=\IR\times \Sigma$, and set
\[
  \phi^+_{\sigma^2/2}
  :=\max\Big \{\phi,\frac{\sigma^2}{2}\Big\}.
\]
By \eqref{eq:bochner-P},
\[
  (\Delta_M-\partial_s)\phi\geq 2K_\Sigma\phi
  \qquad\text{on }\ \Big \{\phi>\frac{\sigma^2}{2}\Big \}.
\]
Since \(K_\Sigma<0\), Kato's inequality
\cite[Section~1]{BP04} yields
\begin{equation}\label{eq:truncated-Bochner}
  (\Delta_M-\partial_s)\phi^+_{\sigma^2/2}
  \geq 2K_\Sigma\phi^+_{\sigma^2/2}
\end{equation}
on \(M\) in the sense of distributions. 

\vspace{2mm}

\noindent\textbf{Step 1. A mean value inequality.}
There exist \(R>0\) and \(C_{\mathrm{mv}}>0\), depending only
 on the fixed geometry, such that
\begin{equation}\label{eq:meanvalueinequality}
  \sup_{B_R(x_0)}\phi^+_{\sigma^2/2}
  \leq C_{\mathrm{mv}}
       \int_{B_{2R}(x_0)}
       \phi^+_{\sigma^2/2}\,\mathrm d\mathrm{vol}_M
\end{equation}
for every \(x_0\in M\), every \(r\geq0\), and every
\(Z\in\mathcal M_A(r)\).

\vspace{2mm}

Fix \(x_0=(s_0,t_0)\in M\), and write
\(B_\rho:=B_\rho(x_0)\).
All choices and constants below are uniform in
\(x_0\). Indeed, the product metric is invariant under $\IR$-translations, and \(\Sigma\) is compact. Thus the local geometry
and the normalized first Dirichlet eigenfunctions are
uniformly controlled as $x_0$ varies.
For \(0<R<\frac12\operatorname{inj}(M)\), let
\(\lambda_1(B_{2R})\) denote the first Dirichlet eigenvalue
of \(-\Delta_M\) on \(B_{2R}\).
The small-ball asymptotics
\cite[Section~2]{Fall09} give
$\lambda_1(B_{2R})\to +\infty$ for $R\to0$, hence we can choose $R$ such that
\begin{equation}\label{eq:assumptionR}
  \lambda_1(B_{2R})+\frac14+2K_\Sigma>0.
\end{equation}
Define \(h:B_{2R}\to\IR\) by
\[
  h(s,t):=e^{-(s-s_0)/2}\phi^+_{\sigma^2/2}(s,t).
\]
A straightforward computation using \eqref{eq:truncated-Bochner} shows that $h$ satisfies 
\begin{equation}
  \Big(-\Delta_M+\frac14
        + 2K_\Sigma\Big)h\leq0.
\label{eq:pdeh}
\end{equation}
Let \(\psi\) be the nonnegative eigenfunction
of \(-\Delta_M\) on \(B_{2R}\) with Dirichlet boundary conditions corresponding to the eigenvalue $\lambda_1(B_{2R})$, normalized to have
\(\|\psi\|_{C^0}=1\). By the strong minimum principle, $\psi$ cannot vanish in the interior of $B_{2R}$, hence we can find \(c_R>0\) such that
\begin{equation}
  c_R\leq\psi\leq1
  \qquad\text{on }\ \overline{B_{3R/2}}.
\label{eq:boundpsi}
\end{equation}
We set \(v:=h/\psi\) and notice that $v>0$ 
on \(B_{3R/2}\), since $\psi$ and $h$ do. Using  \eqref{eq:pdeh} we compute on \(B_{3R/2}\) in the sense of distributions
\[
\begin{aligned}
  0
  &\geq \left(-\Delta_M+\frac14+2K_\Sigma\right)h\\
  &=-\psi\Delta_Mv
    -2\langle\nabla_M\psi,\nabla_M v\rangle
    +\left(\lambda_1(B_{2R})
           +\frac14+2K_\Sigma\right)\psi v.
\end{aligned}
\]
Multiplying by \(-\psi\), rearranging, and using \eqref{eq:assumptionR}, we obtain
\[
  \operatorname{div}(\psi^2\nabla_M v)
  \geq
  \left(\lambda_1(B_{2R})        +\frac14+2K_\Sigma\right)\psi^2v
  \geq 0.
\]
By \eqref{eq:boundpsi}, the divergence-form operator $\text{div}(\psi^2\nabla_M \cdot)$ is uniformly elliptic on \(B_{3R/2}\).
The interior estimate for weak subsolutions
\cite[Theorem~8.17]{GT01}, applied with \(p=2\), gives
\begin{equation}
  \sup_{B_\rho}v
  \leq
  \frac{C}{(\tau-\rho)^{3/2}}
  \left(
    \int_{B_\tau}v^2\,\mathrm d\mathrm{vol}_M
  \right)^{1/2}\!\!\!\!\!\!\! , \qquad \forall R\leq\rho<\tau<3R/2,
\label{eq:Moserp=2}
\end{equation}
with $C>0$ independent of \(\rho,\tau,x_0,r\),
and \(Z\). To obtain \eqref{eq:meanvalueinequality}, we now use a standard interpolation argument on nested balls which allows one to pass from the $L^2$-estimate above to an $L^1$-estimate, and which is reported for completeness. For $R\leq \tau < 3R/2$, set 
\[
  S(\tau):=\sup_{B_\tau}v,
  \qquad
  A:=\int_{B_{3R/2}}\!\!\!\! \! v\,\mathrm d\mathrm{vol}_M,
\]
so that 
$$\int_{B_\tau}v^2\,\mathrm d\mathrm{vol}_M  \leq S(\tau) A.$$
Using \eqref{eq:Moserp=2} and the elementary inequality $ab \leq \frac{a^2}{16} + 4b^2$, we compute for $R\leq \rho<\tau < 3R/2$: 
\begin{align}
S(\rho) & \leq \frac{C}{(\tau-\rho)^{3/2}}
  \left(
    \int_{B_\tau}v^2\,\mathrm d\mathrm{vol}_M
  \right)^{1/2} \nonumber \\ 
  & \leq \frac{C}{(\tau-\rho)^{3/2}} S(\tau)^{1/2} A^{1/2} \label{eq:nested}\\
  &\leq \frac{S(\tau)}{16} + \frac{4C^2}{(\tau-\rho)^3}A. \nonumber
  \end{align}
We now apply \eqref{eq:nested} iteratively to $\rho=\rho_j$ and $\tau=\rho_{j+1}$ where 
$$
  \rho_j:=\frac{3R}{2}-\frac{R}{2^{j+1}},
  \quad j\in \IN_0,
$$
to obtain for $N\in \IN$:
\begin{align}
S(R) = S(\rho_0) &\leq \frac{S(\rho_1)}{16} + 4C^2A \frac{64}{R^3}\nonumber \\ & \leq ....  \nonumber \\ 
&\leq \frac{S(\rho_N)}{2^{4N}} + \frac{4C^2A}{R^3} \sum_{j=0}^{N-1} \frac{2^{3(j+2)}}{2^{4j}}\nonumber \\
& = \frac{S(\rho_N)}{2^{4N}} + \frac{256 C^2A}{R^3} \sum_{j=0}^{N-1} 2^{-j}.\label{eq:nested2}
\end{align}
Since \(v\) is continuous on \(\overline{B_{3R/2}}\),
the \(S(\rho_N)\)'s are uniformly bounded.
Hence the first term in \eqref{eq:nested2} tends to zero. Letting $N\to +\infty$ we therefore obtain 
\begin{equation}
    \sup_{B_R} v = S(R) \leq \frac {c}{R^3} A = \frac {c}{R^3} \int_{B_{3R/2}}\!\!\!\! \! v\,\mathrm d\mathrm{vol}_M,
    \label{eq:meanvalueintermediate}
    \end{equation}
where $c:=512 C^2.$ Finally, we have for $x=(s,t) \in B_{R}$:
\[
  \phi^+_{\sigma^2/2}(s,t)=e^{(s-s_0)/2} h(s,t) \leq e^{R} \psi(s,t) v(s,t) \leq e^{R} v(s,t),
\]
while on the other hand, for $x=(s,t) \in B_{3R/2}$,
\[
  v(s,t)
  =\frac{e^{-(s-s_0)/2}}{\psi(s,t)}
       \phi^+_{\sigma^2/2}(s,t)
  \leq\frac{e^R}{c_R}\phi^+_{\sigma^2/2}(s,t),
\]
where in both cases we have used \eqref{eq:boundpsi}. 
Combining these inequalities with \eqref{eq:meanvalueintermediate} gives
\eqref{eq:meanvalueinequality} with
$$C_{\mathrm{mv}}:= \frac{ce^{2R}}{c_R R^3}$$ 
depending only on the fixed geometry and on \(R\).

\vspace{2mm}

\noindent\textbf{Step 2. An integral bound for the momenta.}
There exists \(C_{\mathrm{int}}>0\), independent of \(r\geq0\),
\(Z\in\mathcal M_A(r)\), and \(s_0\in\mathbb R\), such that
\begin{equation}
  \int_{M_{2R}}
  |P|^2\,\mathrm d \mathrm{vol}_M
  \leq C_{\mathrm{int}},
\label{eq:integralbound}
\end{equation}
where \(R>0\) is as in Step~1 and $M_{2R}:= [s_0-2R,s_0+2R]\times \Sigma$.

\vspace{2mm}

The argument follows the proof of \cite[Equation~(28)]{AB26},
with the projection onto constant momenta replaced by the
\(L^2\)-orthogonal projection onto \(\ker\mathcal D\), where
\(\mathcal D:\Gamma(\mathcal V)\to
C^\infty(\Sigma,\mathbb R^{2n})\) is given by 
\eqref{eq:mathcalDP}.
The formal \(L^2\)-adjoint $\mathcal D^*$
is given, in normalized momentum coordinates, by
\[
  \mathcal D^*v
  =
  \rho^{-1/2}
  \begin{pmatrix}
    \partial_1v_1+\partial_2v_2\\
    \partial_1v_2-\partial_2v_1
  \end{pmatrix},
\]
and a  straightforward computation shows that 
\[
  \mathcal D\mathcal D^*=-\Delta_\Sigma :C^\infty(\Sigma,\mathbb R^{2n})\to C^\infty(\Sigma,\mathbb R^{2n}).
\]
Let \(\lambda_\Sigma>0\) be the first positive eigenvalue
of \(-\Delta_\Sigma\), and denote by
\(\Pi:L^2(\Sigma,\mathcal V)\to L^2(\Sigma,\mathcal V)\) 
the orthogonal projection onto $\ker\mathcal D$.
Since \(\mathcal D\mathcal D^*=-\Delta_\Sigma\), the
Poincaré inequality on \((\ker\mathcal D)^\perp\) gives
\begin{equation}\label{eq:momentum-spectral}
  \|(\text{id}-\Pi)P\|_{L^2(\Sigma)}^2
  \leq\lambda_\Sigma^{-1}
       \|\mathcal DP\|_{L^2(\Sigma)}^2.
\end{equation}

Using \(\mathcal D\), the negative gradient flow equation \eqref{eq:coordinateFloer}
takes the form
\begin{equation}
\left \{ \begin{array}{l}
  \partial_s q+\mathcal DP
  =\beta_r(s)\nabla_{\mathbf q}F^\sigma(Z),\\
  \partial_sP+P_{q(s,\cdot)}
  =P+\beta_r(s)\nabla_PF^\sigma(Z).
\end{array}\right . 
\label{eq:gradientflowcompactness}
\end{equation}
Here \(P_{q(s,\cdot)}=(2\partial q(s,\cdot))^\dagger\) is the momentum associated with \(q(s,\cdot)\). Let $\mathbf q_A$ be as defined in \eqref{eq:qA}, so that the family $(Z_c=(\mathbf q_A+c,P_{\mathbf q_A+c }))_{c\in \mathbb T^{2n}}$ given by \eqref{eq:Zc} is the set of critical points of $\mathbb A_{h_{\text{kin}}}$ contained in $\mathcal C_A$.
Since \(q(s,\cdot)\) and \(\mathbf q_A\) represent the same
homotopy class, there exists $\eta_s:\Sigma\to \IR^{2n}$ such that 
\[
  q(s,\cdot)=\mathbf q_A+\eta_s.
\]
We readily see that 
\[
  P_{q(s,\cdot)}-P_{\mathbf q_A}=\mathcal D^*\eta_s,
\]
with $\mathcal D P_{\mathbf q_A}=0$. 
Since \(\mathcal D^*\eta_s\) is orthogonal to
\(\ker\mathcal D\), we deduce that 
\[
  \Pi P_{q(s,\cdot)}=P_{\mathbf q_A},
\]
hence the $L^2$-orthogonal decomposition of $P_{q(s,\cdot)}$ is 
$$P_{q(s,\cdot)} = P_{\mathbf q_A} + \mathcal D^*\eta_s \in \text{ker} \mathcal D \oplus \text{Im} \mathcal D^*.$$
Applying \(\Pi\) to the second equation in \eqref{eq:gradientflowcompactness} and using the fact that $P_{\mathbf q_A}$ does not depend on $s$, we obtain
\[
\begin{aligned}
  \frac{\mathrm d}{\mathrm ds}
  \bigl(\Pi P(s,\cdot)-P_{\mathbf q_A}\bigr)
  &=\frac{\mathrm d}{\mathrm ds}\bigl(\Pi P(s,\cdot)\bigr)\\
  &=\Pi P(s,\cdot)-P_{\mathbf q_A}
    +\beta_r(s)\Pi\bigl(
      \nabla_PF^\sigma(Z(s,\cdot))
    \bigr).
\end{aligned}
\]
Multiplying by \(e^{-s}\) yields
\[
  \frac{\mathrm d}{\mathrm ds}
  \left[e^{-s}\bigl(\Pi P(s,\cdot)-P_{\mathbf q_A}\bigr)\right]
  =
  e^{-s}\beta_r(s)\Pi\bigl(
    \nabla_PF^\sigma(Z(s,\cdot))
  \bigr),
\]
and since \(P(s,\cdot)\to P_{\mathbf q_A}\) as \(s\to+\infty\),
we obtain 
\[
  \Pi P(s,\cdot)-P_{\mathbf q_A}
  =
  -\int_s^\infty e^{s-\tau}\beta_r(\tau)
      \Pi\bigl(\nabla_PF^\sigma(Z(\tau,\cdot))\bigr)
      \,\mathrm d\tau.
\]
In particular, 
\begin{equation}\label{eq:momentum-kernel}
  \|\Pi P(s,\cdot )\|_{L^2(\Sigma)}^2
  \leq
  2\|P_{\mathbf q_A}\|_{L^2(\Sigma)}^2
  +2\mathrm{Vol}(\Sigma,g_\Sigma)\|\nabla_PF^\sigma\|_{\infty}^2.
\end{equation}
On the other hand, the first equation in \eqref{eq:gradientflowcompactness} yields 
\begin{equation}
  \|\mathcal DP(s,\cdot)\|_{L^2(\Sigma)}^2
  \leq
  2\|\partial_s q(s,\cdot)\|_{L^2(\Sigma)}^2
  +2\operatorname{Vol}(\Sigma,g_\Sigma)
    \|\nabla_{\mathbf q}F^\sigma\|_{\infty}^2.
\label{eq:momentum-kernel2}
\end{equation}
Combining \eqref{eq:momentum-spectral} with \eqref{eq:momentum-kernel} and \eqref{eq:momentum-kernel2} gives
\begin{align*}
  \|P(s,\cdot)\|_{L^2(\Sigma)}^2
  &=
  \|\Pi P(s,\cdot)\|_{L^2(\Sigma)}^2
  +\|(\mathrm{id}-\Pi)P(s,\cdot)\|_{L^2(\Sigma)}^2\\
  &\leq
  C_A(\|F^\sigma\|_{C^1}) + 2\lambda_\Sigma^{-1}
       \|\partial_s q(s,\cdot)\|_{L^2(\Sigma)}^2,
\end{align*}
where the constant 
\begin{align*}
    C_A(\|F^\sigma\|_{C^1}) := 2\|P_{\mathbf q_A}\|_{L^2(\Sigma)}^2
  +2 (1+ \lambda_\Sigma^{-1})\operatorname{Vol}(\Sigma,g_\Sigma)
       \|F^\sigma\|_{C^1}^2
       \end{align*}
 is independent of \(s\), \(r\),
and \(Z\).
Integrating over \([s_0-2R,s_0+2R]\) we finally obtain
\begin{align*}
  \int_{M_{2R}}|P|^2\,\mathrm d \mathrm{vol}_M 
  &\leq
  4RC_A(\|F^\sigma\|_{C^1})+2\lambda_\Sigma^{-1}
  \int_{s_0-2R}^{s_0+2R}
       \|\partial_s q(s,\cdot)\|_{L^2(\Sigma,\IR^{2n})}^2\,\mathrm ds\\
  &\leq 4RC_A(\|F^\sigma\|_{C^1})+2\lambda_\Sigma^{-1}E(Z)\\
  &\leq
  4RC_A(\|F^\sigma\|_{C^1})+ 4\lambda_\Sigma^{-1}
       \|F^\sigma\|_{\mathrm{Hofer}},
\end{align*}
where we used \(|\partial_s q|\leq|\partial_s Z|\)
and Lemma~\ref{lem:Floerenergybounds}.
Thus \eqref{eq:integralbound} holds with
\[
  C_{\mathrm{int}}
  :=4RC_A(\|F^\sigma\|_{C^1})+ 4\lambda_\Sigma^{-1}
       \|F^\sigma\|_{\mathrm{Hofer}}.
\]

\vspace{2mm}

\noindent\textbf{Step 3. Conclusion.}

\vspace{2mm}

For \(x_0=(s_0,t_0)\), we have $B_{2R}\subset M_{2R}.$
Since by definition
\[
  |P|^2
  \leq 2\phi^+_{\sigma^2/2}
  \leq |P|^2+\sigma^2,
\]
combining \eqref{eq:meanvalueinequality} with \eqref{eq:integralbound} yields
\begin{align*}
|P(x_0)|^2 & \leq 2 \sup_{B_R} \phi^+_{\sigma^2/2}\\
        & \leq 2 C_{\text{mv}} \int_{B_{2R}} \phi^+_{\sigma^2/2}\, \mathrm d \mathrm{vol}_M \\
        &\leq C_{\text{mv}} \int_{B_{2R}} \Big (|P|^2 + \sigma^2 \Big)\, \mathrm d \mathrm{vol}_M\\
        &\leq C_{\text{mv}} \big (C_{\text{int}} + 4R \sigma^2 \text{Vol}(\Sigma,g_\Sigma)\big ),
\end{align*}
finishing the proof. 
\end{proof}

We next prove the uniform energy boundedness assumptions needed to apply Walpuski's compactness theory \cite{Wal17} in any compact cylinder contained in $\IR\times \Sigma$.  

\begin{lemma}\label{lem:localenergy}
There exists a constant $c=c(A,C,g_\Sigma)>0$ such that,
for every $r\geq0$, every $Z\in\mathcal M_A(r)$ and all $a<b$,
\[
  \int_{[a,b]\times\Sigma}|\nabla Z|^2\,\mathrm d\mathrm{vol}_M
  \leq
  6\|F^\sigma\|_{\mathrm{Hofer}}
  +c\bigl(1+\|F^\sigma\|_{C^1}^2\bigr)(b-a),
\]
where $C$ is the uniform bound from
Lemma~\ref{lem:Floerbounds}.
\end{lemma}

\begin{proof}
Fix $s\in\mathbb R$ and write $Z_s:=Z(s,\cdot)$.
The Floer equation gives
\[
  \mathfrak J_\nabla Z_s
  =\nabla^V H^\sigma_r(s,\cdot,Z_s)
   -(\partial_sZ)(s,\cdot).
\]
For an oriented orthonormal frame $(e,je)$ on $\Sigma$,
we have
\[
  \mathfrak J_\nabla Z_s
  =\mathfrak J(je)\nabla_eZ_s
   -\mathfrak J(e)\nabla_{je}Z_s.
\]
Using $\mathfrak J(je)\mathfrak J(e)=-I$ and
$\omega_I:=g(I\cdot,\cdot)$, we obtain
\begin{equation}
  |\mathfrak J_\nabla Z_s|^2
  =|\nabla_eZ_s|^2+|\nabla_{je}Z_s|^2
   +2\,\omega_I(\nabla_eZ_s,\nabla_{je}Z_s).
\label{eq:equationformathfrakJ}
\end{equation}
Regard \(P_s\) as a section of \(\mathcal V\), defined in
\eqref{eq:bundleV}, with its induced metric and connection.
Since the vertical metric and complex structure preserve
the \(q\)-\(P\) splitting, 
we obtain
\[
  \omega_I(\nabla_e Z_s,\nabla_{je}Z_s)
  =
  \omega_Q(dq_s(e),dq_s(je))
  +
  \omega_{\mathrm{fib}}(\nabla_eP_s,\nabla_{je}P_s),
\]
where  \(\omega_{\mathrm{fib}}\) denotes 
the restriction of \(\omega_I\) to the momentum directions.
Consequently,
\[
  \int_\Sigma
  \omega_I(\nabla_e Z_s,\nabla_{je}Z_s)\,\nu_\Sigma
  =T_A+B_s,
\]
where
\[
  T_A:=\int_\Sigma q_A^*\omega_Q,
  \qquad
  B_s:=\int_\Sigma
  \omega_{\mathrm{fib}}(\nabla_eP_s,\nabla_{je}P_s)\,\nu_\Sigma.
\]
Here we used that $\omega_Q$ is closed and $q_s$ belongs to
the fixed homotopy class $A$, so that
$\int_\Sigma q_s^*\omega_Q=T_A$.
To estimate $B_s$, define 
\[
  \vartheta_s(X)
  :=\frac12\omega_{\mathrm{fib}}(P_s,\nabla_XP_s),
  \qquad X\in T\Sigma.
\]
Since $\nabla\omega_{\mathrm{fib}}=0$, a direct computation gives
\[
  d\vartheta_s(X,Y)
  =
  \omega_{\mathrm{fib}}(\nabla_XP_s,\nabla_YP_s)
  +\frac12\omega_{\mathrm{fib}}
       \bigl(P_s,R^{\mathcal V}(X,Y)P_s\bigr),
\]
where $R^{\mathcal V}$ is the curvature tensor of the connection on $\mathcal V$.
As $\Sigma$ is closed, the identity above applied to $X= e$ and $Y=je$ together with Stokes' theorem yields
\[
  B_s
  =-\frac12\int_\Sigma
    \omega_{\mathrm{fib}}
       \bigl(P_s,R^{\mathcal V}(e,je)P_s\bigr)\,\nu_\Sigma.
\]
The connection is induced by that of $T\Sigma$, and hence
\[
  |R^{\mathcal V}(e,je)|_{\mathrm{op}}\leq c_{\mathcal V}|K_\Sigma|
\]
for a fixed constant $c_{\mathcal V}$. Using
$|\omega_{\mathrm{fib}}(v,w)|\leq |v|\,|w|$
and Lemma~\ref{lem:Floerbounds}, we conclude that
\[
  |B_s|
  \leq\frac{c_{\mathcal V}}{2}\int_\Sigma
        |K_\Sigma|\,|P_s|^2\,\nu_\Sigma
  \leq\frac{c_{\mathcal V} C^2}{2}
        \int_\Sigma|K_\Sigma|\,\nu_\Sigma.
\]
Integrating \eqref{eq:equationformathfrakJ} and using that $|\nabla_\Sigma Z_s|^2
  =|\nabla_eZ_s|^2+|\nabla_{je}Z_s|^2$, we therefore obtain
\begin{align*}
  \|\nabla_\Sigma Z_s\|_{L^2}^2
  &=
  \|\mathfrak J_\nabla Z_s\|_{L^2}^2-2T_A-2B_s\\
  &\leq
  \|\mathfrak J_\nabla Z_s\|_{L^2}^2
  +2|T_A|
  +c_{\mathcal V} C^2\int_\Sigma|K_\Sigma|\,\nu_\Sigma.
\end{align*}
The Floer equation then yields, writing $V_\Sigma:=\operatorname{Vol}(\Sigma,g_\Sigma)$,
\begin{align*}
  \|\mathfrak J_\nabla Z_s\|_{L^2}^2
  &\leq
  2\|(\partial_sZ)(s,\cdot)\|_{L^2}^2
  +2\|\nabla^V H_r^\sigma(s,\cdot,Z_s)\|_{L^2}^2\\
  &\leq
  2\|(\partial_sZ)(s,\cdot)\|_{L^2}^2
  +4V_\Sigma\bigl(C^2+\|F^\sigma\|_{C^1}^2\bigr),
\end{align*}
where we have used that, by definition of $H_r^\sigma$,
\[
  |\nabla^V H_r^\sigma(s,t,Z_s(t))|
  \leq C+\|F^\sigma\|_{C^1}.
\]
Combining these estimates gives
\[
  \|\nabla_\Sigma Z_s\|_{L^2}^2
  \leq
  2\|(\partial_sZ)(s,\cdot)\|_{L^2}^2
  +c\bigl(1+\|F^\sigma\|_{C^1}^2\bigr),
\]
where $c$ depends only on $A$, $C$, and $g_\Sigma$.
Finally, integrating over $s\in[a,b]$, and using Lemma \ref{lem:Floerenergybounds}, we find
\begin{align*}
  \int_{[a,b]\times\Sigma}|\nabla Z|^2\,\mathrm d \mathrm{vol}_M
  & \leq
  3E(Z)+c\bigl(1+\|F^\sigma\|_{C^1}^2\bigr)(b-a)\\ 
  & \leq
  6\|F^\sigma\|_{\mathrm{Hofer}}
  +c\bigl(1+\|F^\sigma\|_{C^1}^2\bigr)(b-a),
\end{align*}
as claimed.
\end{proof}

We are now in position to prove compactness. We give a proof based on Walpuski's theory \cite{Wal17}, following the strategy of \cite{AB26}:
we exclude bubbling and residual singularities by analysing the
holomorphic and tri-holomorphic spheres that they would produce.
We shall emphasize that, in the present setting, compactness can also be proved by a more elementary elliptic argument. Indeed, the flatness of the fibres
eliminates the quadratic target-connection terms in the second-order
equation, allowing one to obtain derivative bounds by elliptic
bootstrapping from the uniform $C^0$ and local energy bounds.
Such an argument, as well as the subcritical Heinz trick, relies on
the special geometry of the flat setting and does not directly
extend to general hyperk\"ahler fibres.

\begin{proposition}\label{prop:compactness}
Consider sequences $(r_k) \subset [0,+\infty)$ and $(s_k)\subset \IR$ such that the translated cut-off functions $\beta_{r_k}(\cdot +s_k)\to \beta_\infty$ in $C^\infty_{\text{loc}}(\mathbb R)$ for some $\beta_\infty:\IR\to [0,1]$ smooth, and let $(Z_k)\subset \mathcal M_A(r_k)$.
Then, a subsequence of the translates $u_k:=Z_k(\cdot+ s_k)$ converges in the $C^\infty_{\text{loc}}$-topology to a smooth solution $u=(q,P)$ of  the Fueter equation
\begin{equation}
  \sum_{\alpha=1}^3 \mathcal I(v_\alpha)\nabla_{v_\alpha}u=I\nabla^V H_\infty(u),
\label{eq:limiting}
\end{equation}
where $H_\infty:=H_{\mathrm{kin}}+\beta_\infty F^\sigma$ is the limiting Hamiltonian. Moreover, 
$$|P(s,t)|\le C,\ \forall (s,t)\in \IR\times \Sigma, \quad \int_{\mathbb R\times\Sigma}|\partial_s u|^2\le 2\|F^\sigma\|_{\mathrm{Hofer}},$$
where  $C>0$ is the constant given by Lemma \ref{lem:Floerbounds}.
\end{proposition}

\begin{proof}
Set \(M_\mu:=[-\mu,\mu]\times\Sigma\) and
\(\mathfrak X:=\widetilde W\). The sections \(u_k\) satisfy
\begin{equation}
  \sum_{\alpha=1}^3
  \mathcal I(v_\alpha)\nabla_{v_\alpha}u_k
  =\mathfrak p_k(s,u_k),
  \label{eq:Walpuskicomp}
  \end{equation}
  with \[
  \mathfrak p_k(s,w)
  :=I\nabla^V\bigl(H_{\mathrm{kin}}
       +\beta_{r_k}(s+s_k)F^\sigma\bigr)(w)
\]
converging to $I\nabla^V H_\infty$ in \(C^\infty_{\mathrm{loc}}\) by assumption.
By Section~\ref{sec:3}, Equation \eqref{eq:Walpuskicomp} lies in the 
geometric framework of Walpuski's compactness theory.

By Lemmas~\ref{lem:Floerbounds} and~\ref{lem:localenergy},
the images of \(u_k\) over \(M_{\mu+1}\) lie in a
fixed compact subset of \(\mathfrak X\), and their energies
on \(M_{\mu+1}\) are uniformly bounded. The local estimates
and bubbling analysis underlying \cite[Theorem~1.9]{Wal17}
therefore apply on \(M_\mu\), with uniform constants.
After passing to a subsequence, \(u_k\) converges, away from a closed blow-up set
\(S\subset M_\mu\) with \(\mathcal H^1(S)<\infty\), in the
\(C^\infty_{\mathrm{loc}}\)-topology to a section $u$ defined on $M_\mu\setminus S$  which solves \eqref{eq:limiting}. The blow-up set $S$ can be decomposed as 
$$S=\Gamma\cup\operatorname{sing}(u),$$ 
where \(\Gamma\), the bubbling locus, is the rectifiable support of the defect measure $\Theta$, and the set of non-removable singularities $\text{sing}(u)$ satisfies 
\(\mathcal H^1(\operatorname{sing}(u))=0\).
Moreover, at every point of differentiability \(x\in\Gamma\),
there exists a nonconstant \((-\mathcal I(v))\)-holomorphic
sphere in \(\mathfrak X_x\), where \(v\in T_x\Gamma\) is a
unit tangent vector.

\vspace{1mm}

\textbf{Step 1.} $\Gamma=\emptyset$.

\vspace{1mm}

Let $x\in \Gamma$ be a point of differentiability. Since the fibre $\mathfrak X_x\cong\mathbb T^{2n}\times\mathbb C^n$ is aspherical and $\omega_{-\mathcal I(v)}$ is closed, every $(-\mathcal I(v))$-holomorphic
sphere, $v\in T_x\Gamma$ unit vector, has energy
$$\frac 12 \int_{S^2} |\mathrm dz|^2 \, \nu_{S^2}=\int_{S^2}z^*\omega_{-\mathcal I(v)}=\langle[\omega_{-\mathcal I(v)}],z_*[S^2]\rangle=0$$
and is therefore constant. It follows that $\mathcal H^1(\Gamma)=0$ and hence in particular $\mathcal H^1(S)=0$. 
Recalling that $\Gamma = \text{supp} (\theta \mathcal H^1\lfloor S)$, with $\Theta$ bounded from above on $M_\mu$ because upper semi-continuous, we obtain 
$$\Theta\mathcal H^1 \lfloor S (A) = \int_{A\cap S} \Theta \, \mathrm d \mathcal H^1 \leq \|\theta\|_{L^\infty(M_\mu)} \mathcal H^1(S) = 0$$
for any open set $A\subset M_\mu$.
Therefore, $\Theta\mathcal H^1 \lfloor S$ is the zero measure and its support $\Gamma$ is empty.

\vspace{1mm}

\textbf{Step 2.} $\text{sing}(u) = \emptyset$.

\vspace{1mm}

Suppose that \(x\in\operatorname{sing}(u)\). Since
the fibres of $\mathfrak X$ have no non-constant holomorphic spheres for any complex structure in the hyperk\"ahler sphere, we can apply the tangent-map argument of \cite[Section~5.1]{Esf23} adapted to Hamiltonian perturbations, as done in \cite[Section~6]{AB26} in the CRPS framework.
Thus, let \(z=(z^1,z^2,z^3)\) be normal coordinates centred at \(x\).
Trivialize \(\mathfrak X\) using a local unitary frame of
\(T^{1,0}\Sigma\) and the parallel frame of \(T\mathbb T^{2n}\), and write
\[
  \nabla_{\partial_{z^i}}u
  =\partial_{z^i}u+A_i(z,u),
  \qquad
  v_\alpha=\sum_{i=1}^3 e_\alpha^i(z)\partial_{z^i},
\]
where \(A_i\) are the vertical vector fields representing the
connection. The endomorphisms \(\mathcal I(v_\alpha)\) are
independent of the fibre variable, so we set
\[
  C^i(z):=\sum_{\alpha=1}^3
  e_\alpha^i(z)\mathcal I(v_\alpha)(z).
\]
Equation~\eqref{eq:limiting} then becomes
\[
  \sum_{i=1}^3 C^i(z)\partial_{z^i}u
  =
  \mathfrak p_\infty(z,u)
  -\sum_{i=1}^3 C^i(z)A_i(z,u).\]
For the rescaled \(u_\rho(y):=u(\rho y)\), $\rho>0$, we thus obtain
\begin{equation}
  \sum_{i=1}^3 C^i(\rho y)\partial_{y^i}u_\rho
  =
  \rho\left[
    \mathfrak p_\infty(\rho y,u_\rho)
    -\sum_{i=1}^3 C^i(\rho y)
                    A_i(\rho y,u_\rho)
  \right].
\label{eq:rescaledFueter}
\end{equation}
The expression in brackets is uniformly bounded. Indeed, it is a smooth function of $(z,w)$ evaluated at $(\rho y,u_\rho)$ which, by  Lemma \ref{lem:Floerbounds}, has image contained in the compact set $M_\mu \times \{|P|\leq C\}$. Hence the right-hand side of \eqref{eq:rescaledFueter} tends to
zero as \(\rho\to0\), while \(C^i(\rho y)\to C^i(0)=\mathcal I_x(\partial_{z^i}|_x)\).
The error terms in the almost monotonicity formula likewise
vanish under rescaling, and the absence of holomorphic spheres
excludes a defect measure in the blow-up limit. Thus the
tangent-map construction of \cite[Section~5.1]{Esf23} applies and yields a non-constant map
\[
  \Phi_x:T_xM\setminus\{0\}\longrightarrow\mathfrak X_x
\]
satisfying the unperturbed Fueter equation on $T_xM$
\[
  \sum_{i=1}^3 \mathcal I_x(\partial_{z^i}|_x)\,\partial_{y^i}\Phi_x=0,
\]
with the hyperk\"ahler structures frozen at $x$. By \cite[Section~5.1]{Esf23},
\(\Phi_x\) is homogeneous of degree zero, and its restriction
\[
  \phi_x:=\Phi_x|_{S(T_xM)}:
  S(T_xM)\cong S^2\longrightarrow\mathfrak X_x
\]
is a nonconstant tri-holomorphic, hence harmonic, sphere. This is impossible: every harmonic sphere in
\(\mathfrak X_x\cong\mathbb T^{2n}\times\mathbb C^n\)
lifts to a harmonic map into \(\mathbb R^{4n}\), which is then necessarily constant. 

\vspace{1mm}

\textbf{Step 3.} Conclusion.

\vspace{1mm}

By Steps~1 and~2, \(S=\emptyset\), so that $u_k$ converges in $C^\infty(M_\mu)$ to \(u\). A diagonal argument as
\(\mu\to\infty\) gives a smooth section \(u\) on all of \(M\)
satisfying \eqref{eq:limiting}.
Writing \(u_k=(q_k,P_k)\) and \(u=(q,P)\), the bound $\{|P|\leq C\}$ follows from the pointwise convergence $P_k\to P$ and Lemma~\ref{lem:Floerbounds}. Similarly, for every \(\mu>0\),
\[
  \int_{M_\mu}|\partial_su|^2\,\mathrm d\mathrm{vol}_M
  =
  \lim_{k\to\infty}
  \int_{M_\mu}|\partial_su_k|^2\,\mathrm d\mathrm{vol}_M
  \leq 2\|F^\sigma\|_{\mathrm{Hofer}},
\]
by Lemma~\ref{lem:Floerenergybounds} and translation invariance
of the total energy. Letting \(\mu\to\infty\) gives
\[
  E(u)=\int_M|\partial_su|^2\,\mathrm d\mathrm{vol}_M
  \leq 2\|F^\sigma\|_{\mathrm{Hofer}},
\]
as claimed.
\end{proof}


\section{Fredholm property and transversality}

\label{sec:Fredholm}

We use the gradient-flow form \eqref{eq:gradientflow} of the
perturbed Fueter equation. Fix \(r\geq0\) and \(Z\in\mathcal M_A(r)\), with asymptotic limits
\(Z_{c_-}\) and \(Z_{c_+}\).

Using the parallel frame of \(T\mathbb T^{2n}\) and the
splitting of Section~2.2, we identify, for every section \(Z\) of
\(\widetilde W\),
\[
  Z^*V^C\cong\pr_\Sigma^*V_\Sigma,
  \qquad
  V_\Sigma:=(\Sigma\times\IR^{2n})\oplus\mathcal V\longrightarrow\Sigma,
\]
where \(\mathcal V\) is the bundle from Section~4.1. The first summand
corresponds to the \(\mathbf q\)-directions and the second to the
momentum directions. Let
\[
  B\colon W^{1,2}(\Sigma;V_\Sigma)\longrightarrow L^2(\Sigma;V_\Sigma),
  \qquad
  B\xi:=\mathfrak J_\nabla\xi-\xi_P,
\]
where \(\xi_P\) denotes the \(\mathcal V\)-component of \(\xi\). Since
\(H_{\mathrm{kin}}=\frac12|P|^2\) is quadratic and the target is flat,
\(B\) is the linearization of
\(Z\mapsto\mathfrak J_\nabla Z-\nabla^VH_{\mathrm{kin}}(Z)\) at every
\(Z_c\), that is, the \(L^2\)-Hessian of \(\mathbb A_{h_{\mathrm{kin}}}\)
at \(Z_c\) with respect to \(g\) and \(\nu_\Sigma\). In particular, \(B\)
does not depend on \(c\in\mathbb T^{2n}\). It is a self-adjoint
first-order elliptic operator on the closed surface \(\Sigma\), so its
spectrum is real and discrete, and we set
\[
  \delta_0:=\min\bigl\{|\lambda|\;\big|\;
       \lambda\in\operatorname{spec}(B)\setminus\{0\}\bigr\}>0.
\]
Through the connection on \(\mathcal V\), the operator \(B\), and hence
\(\delta_0\), depends on \((\Sigma,g_\Sigma)\).

\begin{lemma}\label{lem:expdecay}
Let \(Z\in\mathcal M_A(r)\) with asymptotic limits \(Z_{c_\pm}\). For every
\(k\geq0\) there is a constant \(C_k=C_k(Z)\) such that
\begin{align}
&\|Z(s,\cdot)-Z_{c_+}\|_{C^k(\Sigma)}\leq C_k\,e^{-\delta_0 s}
  \quad(s\geq L_r+1),\\
&\|Z(s,\cdot)-Z_{c_-}\|_{C^k(\Sigma)}\leq C_k\,e^{\delta_0 s}
  \quad(s\leq-1),
   \end{align}
where the differences are taken in the affine structure of the fibres of
\(\widetilde W\).
\end{lemma}

\begin{proof}
For \(s\geq L_r+1\) we have \(\beta_r(s)=0\), so \(H_r^\sigma=H_{\mathrm{kin}}\).
Since \(Z(s,\cdot)\to Z_{c_+}\) uniformly, there is \(s_1\geq L_r+1\) such
that for \(s\geq s_1\) the difference \(\zeta(s):=Z(s,\cdot)-Z_{c_+}\) is a
well-defined section of \(V_\Sigma\); its \(\mathbf q\)-component is the
small lift of \(q(s,\cdot)-(\mathbf q_A+c_+)\). Since \(Z_{c_+}\) is an
\(s\)-independent solution and the kinetic gradient equation is affine
linear in the flat trivialization, we get
\(\partial_s\zeta+B\zeta=0\) for \(s\geq s_1\). Expanding in an
\(L^2\)-orthonormal eigenbasis of \(B\) gives
\(\zeta_\lambda(s)=e^{-\lambda(s-s_1)}\zeta_\lambda(s_1)\). Since
\(\zeta(s)\to0\), all components with \(\lambda\leq0\) vanish, hence
\(\|\zeta(s)\|_{L^2}\leq e^{-\delta_0(s-s_1)}\|\zeta(s_1)\|_{L^2}\).
Interior elliptic estimates for \(\partial_s+B\) on
\([s-1,s+1]\times\Sigma\) upgrade this to the \(C^k\)-estimate. The
negative end is treated in the same way.
\end{proof}

Fix \(p>3\). This guarantees
\(W^{1,p}\hookrightarrow C^0\) in dimension three, which is needed below
for the Banach manifold \(\mathcal B_A\) of continuous sections; the
Fredholm statements hold for every \(1<p<\infty\).
For \(\delta>0\), choose a smooth positive function
\(w_\delta\colon\mathbb R\to(0,\infty)\) equal to
\(e^{\delta|s|}\) for \(|s|\geq1\). On the vertical bundle
\(Z^*V^C\to\mathbb R\times\Sigma\), define
\begin{align}
  L^p_\delta(Z^*V^C)
  &:=\{\xi\mid w_\delta\xi\in L^p(Z^*V^C)\},\\
  W^{1,p}_\delta(Z^*V^C)
  &:=\{\xi\mid w_\delta\xi\in W^{1,p}(Z^*V^C)\},
\end{align}
with norms \(\|\xi\|_{L^p_\delta}:=\|w_\delta\xi\|_{L^p}\) and
\(\|\xi\|_{W^{1,p}_\delta}:=\|w_\delta\xi\|_{W^{1,p}}\).

To allow the two asymptotic limits to vary independently in the
family \(\{Z_c\}_{c\in\mathbb T^{2n}}\), set
\[
  \mathcal X^{1,p}_\delta(Z)
  :=T_{c_-}\mathbb T^{2n}
    \oplus W^{1,p}_\delta(Z^*V^C)
    \oplus T_{c_+}\mathbb T^{2n}.
\]
Using the translation action on the target, regard
\(v_\pm\in T_{c_\pm}\mathbb T^{2n}\cong\ker B\) as infinitesimal translations,
that is, as \(s\)-independent sections of \(V_\Sigma\) with
vanishing \(\mathcal V\)-component. Fix a smooth function
\(\chi_-\colon\mathbb R\to[0,1]\) with \(\chi_-=1\) on \((-\infty,-1]\)
and \(\chi_-=0\) on \([0,\infty)\), and set
\(\chi_+(s):=\chi_-(L_r-s)\). Thus \(\chi_+=1\) on \([L_r+1,\infty)\) and
\(\chi_+=0\) on \((-\infty,L_r]\).
Then \((v_-,\xi,v_+)\) represents the
variation \(\chi_-v_-+\xi+\chi_+v_+\) along \(Z\).

\begin{lemma}\label{lem:Fredholm}
If
\[
  0<\delta<\delta_0
  =\min\bigl\{|\lambda|\mid
       \lambda\in\operatorname{spec}(B)\setminus\{0\}\bigr\},
\]
then the extended linearization
\begin{align*}
 & D_Z^{\mathrm{MB}}\colon
  \mathcal X^{1,p}_\delta(Z)\longrightarrow L^p_\delta(Z^*V^C),
\\
 & D_Z^{\mathrm{MB}}(v_-,\xi,v_+)
  :=D_Z\bigl(\chi_-v_-+\xi+\chi_+v_+\bigr),
\end{align*}
is Fredholm of index \(2n\), where \(D_Z\) is the linearization at \(Z\) of
\eqref{eq:gradientflow} with Hamiltonian \(H_r^\sigma\).
Moreover, for \(r=0\) and \(Z=Z_c\), the operator
\(D^{\mathrm{MB}}_{Z_c}\) is surjective, and its kernel consists of the
triples \((v,(1-\chi_--\chi_+)v,v)\) with \(v\in\ker B\).
\end{lemma}

\begin{proof}
We first note that $\ker B\cong\mathbb{R}^{2n}$ consists of the infinitesimal
translations of $Z_c$. Indeed, since $B$ is the Hessian of $\mathbb{A}_{h_{\rm kin}}$
at $Z_c$, the equation $B\xi=0$ for $\xi=(\zeta,\xi_P)$, with
$\zeta\colon\Sigma\to\mathbb{R}^{2n}$, is the linearization of the CRMS Hamilton
equations (4) with $H_{\rm loc}=\tfrac12|p|^2$. These are linear in the flat
trivialization, so $\xi\in\ker B$ if and only if $D\xi_P=0$ and $\xi_P=D^*\zeta$, where
$D^*\zeta=\rho^{-1/2}\big(\partial_1\zeta_1+\partial_2\zeta_2,\ \partial_1\zeta_2-\partial_2\zeta_1\big)$
is the formal $L^2$-adjoint of the operator $D$ from (12). Hence
$-\Delta_\Sigma\zeta=DD^*\zeta=0$, so $\zeta$ is constant on the closed connected
surface $\Sigma$ and $\xi_P=D^*\zeta=0$. Conversely, every constant
$\zeta\in\mathbb{R}^{2n}$ (with $\xi_P=0$) lies in $\ker B$.

Let \(D_Z\) denote the linearization in the section variable. It is elliptic. On both ends, i.e.\ for \(s\leq-1\) and \(s\geq L_r+1\),
\(H_r^\sigma=H_{\mathrm{kin}}\), and in the flat
target trivialization the kinetic gradient equation is linear
in affine coordinates. Hence in both ends we have \(D_Z=\partial_s+B\).
The operator \(B\) is self-adjoint and elliptic on the closed
surface \(\Sigma\). Conjugating \(D_Z\) by a weight equal to
\(e^{\delta|s|}\) on the ends gives the tangential operators
\(B+\delta\) at \(-\infty\) and \(B-\delta\) at \(+\infty\). Both are invertible, since
\(\pm\delta\notin\operatorname{spec}(B)\) by the choice of \(\delta\). The Fredholm theorem for elliptic operators
on cylindrical ends {\color{chg}\cite{LM85}} therefore
applies to
\[
  D_Z\colon W^{1,p}_\delta(Z^*V^C)
       \longrightarrow L^p_\delta(Z^*V^C).
\]

Since \(D^{\mathrm{MB}}_Z\) is a finite-dimensional extension of the domain of a
Fredholm operator, it is therefore Fredholm.

To compute the index, note that 
\(D_Z=\partial_s+B+K_Z\), where \(K_Z\) is a zeroth-order operator
supported in \([-1,L_r+1]\times\Sigma\). The homotopy
\(\tau\mapsto\partial_s+B+\tau K_Z\), \(\tau\in[0,1]\), consists of Fredholm
operators with the same asymptotic operators, so the index of
\(D^{\mathrm{MB}}_Z\) equals that of the extended operator of
\(\partial_s+B\), which is \(D^{\mathrm{MB}}_{Z_c}\) for \(r=0\).

Let \(r=0\) and \(Z=Z_c\), so that \(D_{Z_c}=\partial_s+B\) on all of
\(\mathbb R\times\Sigma\). If
\(\hat\xi=\chi_-v_-+\xi+\chi_+v_+\) satisfies \((\partial_s+B)\hat\xi=0\),
then each eigencomponent is of the form \(e^{-\lambda s}\hat\xi_\lambda\).
Boundedness at both ends forces \(\hat\xi_\lambda=0\) for \(\lambda\neq0\),
so \(\hat\xi=v\in\ker B\) is constant, and \(v_-=v_+=v\). Conversely, every
such triple lies in the kernel. Hence \(\dim\ker D^{\mathrm{MB}}_{Z_c}=2n\).
Now let \(\eta\in L^q_{-\delta}(Z_c^*V^C)\), \(1/p+1/q=1\), annihilate the
image of \(D^{\mathrm{MB}}_{Z_c}\). Testing with compactly supported
\(\xi\) gives \((-\partial_s+B)\eta=0\), so
\(\eta=\sum_\lambda e^{\lambda s}\eta_\lambda\). The condition
\(e^{-\delta|s|}\eta\in L^q\) forces \(|\lambda|<\delta\), hence
\(\lambda=0\), and \(\eta\in\ker B\) is \(s\)-independent. Testing with
\((v_-,0,0)\) gives
\[
  0=\bigl\langle\eta,D_{Z_c}(\chi_-v_-)\bigr\rangle
   =\int_{\mathbb R}\chi_-'(s)\,ds\;\langle\eta,v_-\rangle_{L^2(\Sigma)}
   =-\langle\eta,v_-\rangle_{L^2(\Sigma)}
\]
for every \(v_-\in\ker B\), so \(\eta=0\). Thus \(D^{\mathrm{MB}}_{Z_c}\) is
surjective with index \(2n\). In particular, \(D^{\mathrm{MB}}_Z\) also has index \(2n\) for every $Z$.
\end{proof}

In particular, \(\mathcal M_A(0)=\{Z_c\}_{c\in\mathbb T^{2n}}\cong\mathbb T^{2n}\) is cut
out transversally, and no perturbation is needed at \(r=0\).

Next we turn to transversality for \(r>0\). We perturb the Hamiltonian
in the region where it already depends on \(s\), and only for momenta
below the cut-off level. Assume from now on that
\(\sigma>\|P_{\mathbf q_A}\|_{C^0(\Sigma)}\), which we may by enlarging
\(\sigma\) in Section~4.3. Fix \(R>0\), an integer \(\ell\geq2n+3\) and
\(\varepsilon>0\). Let \(\mathcal G_R\) be the Banach space of
\(C^\ell\)-functions
\[
  G\colon[0,R]\times\mathbb R\times W\longrightarrow\IR,
  \qquad (r,s,w)\longmapsto G_r(s,w),
\]
such that
\begin{enumerate}
\item \(G_r(s,\cdot)=0\) unless \(r>0\) and \(s\in(-1,L_r+1)\); in
  particular \(G_0\equiv0\);
\item \(G_r(s,\cdot)\) vanishes on \(\{|P|\geq\sigma\}\).
\end{enumerate}
Since the support of these functions lies in the compact set
\([0,R]\times[-1,L_R+1]\times\{|P|\leq\sigma\}\), the space
\(\mathcal G_R\) is separable. Let
\(\mathcal G_{R,\varepsilon}:=\{G\in\mathcal G_R\mid\|G\|_{C^\ell}<\varepsilon\}\).

For $G\in\mathcal{G}_{R,\varepsilon}$, let $\mathcal{M}_A(r;G)$ be the space of
finite-energy sections of class $W^{1,p}_{\rm loc}$ (hence $W^{\ell,p}_{\rm loc}$
by elliptic regularity) that solve (7) with $H^\sigma_r$ replaced by
$H^\sigma_r+G_r$, with the same asymptotic conditions as $\mathcal{M}_A(r)$, and set
\[
  \mathcal M_A^{[0,R]}(G):=\bigl\{(r,Z)\;\big|\;r\in[0,R],\
  Z\in\mathcal M_A(r;G)\bigr\}.
\]

By (2), \(H_r^\sigma+G_r=H_{\mathrm{kin}}\) on
\(\{|P|\geq\sigma\}\).
The proof of Lemma~\ref{lem:Floerbounds} carries over with
an adapted constant, using the perturbed energy and momentum
estimates in Remark~\ref{rem:removing-perturbations}.

\begin{lemma}\label{lem:transversality}
There is a residual subset $\mathcal{G}^{\rm reg}_{R,\varepsilon}\subset
\mathcal{G}_{R,\varepsilon}$ such that for every
$G\in\mathcal{G}^{\rm reg}_{R,\varepsilon}$:
\begin{enumerate}
\item for every $Z\in\mathcal{M}_A(R;G)$, the operator $D^{\rm MB}_Z$ is
surjective, so $\mathcal{M}_A(R;G)$ is a $C^{\ell-1}$-manifold of dimension $2n$;
\item $\mathcal{M}^{[0,R]}_A(G)$ is a $C^{\ell-1}$-manifold of dimension $2n+1$
with boundary $\mathcal{M}_A(0)\sqcup\mathcal{M}_A(R;G)$, where
$\mathcal{M}_A(0)\cong\mathbb{T}^{2n}$.
\end{enumerate}
If moreover $G$ is smooth, then $\mathcal{M}_A(R;G)$ and
$\mathcal{M}^{[0,R]}_A(G)$ are smooth manifolds.
\end{lemma}

\begin{proof}
Let \(\mathcal B_A\) denote the Banach manifold of sections
\(Z\colon\mathbb R\times\Sigma\to\widetilde W\) of the form
\(Z=\exp_{Z^{\mathrm{ref}}_{c_-,c_+}}(\xi)\) with \(c_\pm\in\mathbb T^{2n}\) and
\(\xi\in W^{1,p}_\delta\), where \(Z^{\mathrm{ref}}_{c_-,c_+}\) is a smooth reference section for each coordinate chart that agrees with \(Z_{c_-}\) for \(s\leq-1\) and with \(Z_{c_+}\)
for \(s\geq L_R+1\). Its tangent spaces are the spaces
\(\mathcal X^{1,p}_\delta(Z)\), and by Lemma~\ref{lem:expdecay} every
\(Z\in\mathcal M_A(r;G)\) lies in \(\mathcal B_A\). Consider the universal
section
\[
\begin{aligned}
&\mathcal F\colon[0,R]\times\mathcal B_A\times\mathcal G_{R,\varepsilon}
\longrightarrow\mathcal E,\\
&\mathcal F(r,Z,G)
=\partial_sZ+\mathfrak J_\nabla Z-\nabla^V\bigl(H_r^\sigma+G_r\bigr)(Z),
\end{aligned}
\]
where \(\mathcal E\) is the Banach bundle with fibres
\(L^p_\delta(Z^*V^C)\). \(\mathcal F\) is of class \(C^{\ell-1}\) and its
vertical differential at a zero \((r,Z,G)\) is
\[
  D\mathcal F_{(r,Z,G)}(\varrho,\hat\xi,\Gamma)
  =D^{\mathrm{MB}}_Z\hat\xi-\nabla^V\Gamma_r(Z)
   +\varrho\,\partial_r\mathcal F(r,Z,G).
\]
We claim that \(D\mathcal F_{(r,Z,G)}\) is surjective, already when
restricted to \(\varrho=0\). For \(r=0\) this follows from
Lemma~\ref{lem:Fredholm}, since \(G_0\equiv0\) and \(Z=Z_c\). Let \(r>0\)
and suppose that \(\eta\in L^q_{-\delta}(Z^*V^C)\), \(1/p+1/q=1\),
annihilates the image. Choosing \(\Gamma=0\) shows that \(\eta\) annihilates
the image of \(D^{\mathrm{MB}}_Z\). In particular \(D_Z^*\eta=0\), and by
elliptic regularity \(\eta\) is in $W^{\ell,p}_{\loc}$, in particular, $\eta$ is continuous.

The open set
\[
  U:=\bigl\{(s,t)\in(-1,L_r+1)\times\Sigma\;\big|\;
  |P(Z(s,t))|<\sigma\bigr\}
\]
is nonempty. Otherwise \(H_r^\sigma+G_r\) agrees with \(H_{\mathrm{kin}}\) along
\(Z\) on \((-1,L_r+1)\times\Sigma\), and hence everywhere. Then \(Z\) is a
kinetic gradient line between points of \(\mathcal H_A\), so its energy is
\(a_A-a_A=0\) and \(Z=Z_c\) for some \(c\). But then
\(|P(Z)|=|P_{\mathbf q_A}|<\sigma\), a contradiction.

\(D_Z^*\) is a Dirac-type operator: \(D_ZD_Z^*\) has the principal symbol of
the Laplacian. By Aronszajn's unique continuation theorem \cite{Aro57},
\(\eta\) cannot vanish on the nonempty open set \(U\) unless
\(\eta\equiv0\). Choose \((s_0,t_0)\in U\) with \(\eta(s_0,t_0)\neq0\), a
cut-off \(\varphi\geq0\) on \(\mathbb R\times\Sigma\) supported near
\((s_0,t_0)\) in \(U\) with \(\varphi(s_0,t_0)>0\), a cut-off \(\theta\geq0\)
on \((0,R]\) supported near \(r\) with \(\theta(r)=1\), and a cut-off
\(\chi\) on the fibres equal to one near \(0\). In the affine fibre
coordinates define
\[
  \Gamma_{r'}(s,t,w):=\theta(r')\,\varphi(s,t)\,
  \chi\bigl(w-Z(s,t)\bigr)\,
  \bigl\langle\eta(s,t),w-Z(s,t)\bigr\rangle .
\]
For \(\operatorname{supp}\chi\) small, \(\Gamma\in\mathcal G_R\). Moreover
\(\nabla^V\Gamma_r(Z)=\varphi\,\eta\), and hence
\[
  \bigl\langle\eta,D\mathcal F_{(r,Z,G)}(0,0,\Gamma)\bigr\rangle
  =-\int_{\mathbb R\times\Sigma}\varphi\,|\eta|^2\,ds\,\nu_\Sigma<0,
\]
a contradiction. Thus \(D\mathcal F\) is surjective, and the universal
moduli space \(\mathcal F^{-1}(0)\) is a \(C^{\ell-1}\)-Banach manifold.

The projections \(\mathcal F^{-1}(0)\to\mathcal G_{R,\varepsilon}\) and
\(\mathcal F^{-1}(0)\cap\{r=R\}\to\mathcal G_{R,\varepsilon}\) are Fredholm of
index \(2n+1\) and \(2n\), respectively, by Lemma~\ref{lem:Fredholm}.
Since \(\ell-1>2n+1\), the Sard--Smale theorem shows that their sets of
regular values are residual; let \(\mathcal G^{\mathrm{reg}}_{R,\varepsilon}\) be
their intersection. For \(G\in\mathcal G^{\mathrm{reg}}_{R,\varepsilon}\), (1) holds,
and \(\mathcal M_A^{[0,R]}(G)\) is a $C^{\ell-1}$-manifold of dimension \(2n+1\). Its
boundary over \(r=0\) is \(\mathcal M_A(0)\), which is cut out
transversally by Lemma~\ref{lem:Fredholm}, and its boundary over \(r=R\) is
\(\mathcal M_A(R;G)\). This proves (2).
\end{proof}

\begin{remark}[Evaluation maps]
The cup-length argument of Section~4.3 also requires the evaluation maps
\[
  \ev_r\colon\mathcal \mathcal M_A^{[0,R]}(G)\longrightarrow(\mathbb T^{2n})^{2n},
  \qquad (r,Z)\longmapsto\bigl(\pi_QZ(jr,t_0)\bigr)_{j=1}^{2n},
\]
to be
transverse to the products of stable and unstable manifolds of the Morse
functions \(f_1,\dots,f_{2n}\) with Riemannian metrics \(g_1,\dots,g_{2n}\) on \(\mathbb T^{2n}\) used there. Since
\((\mathbb T^{2n})^{2n}\) acts transitively on itself by translations,
Kleiman's transversality theorem \cite{Kle74} shows that this holds after
replacing each pair \((f_j,g_j)\) by \((f_j\circ\tau_{a_j},\tau_{a_j}^*g_j)\) for a generic translation
\(\tau_{a_j}\), \(a_j\in\mathbb T^{2n}\).
\end{remark}

\begin{remark}[Estimates for perturbed trajectories]
\label{rem:removing-perturbations}
For \(G\in\mathcal G_{R,\varepsilon}\), differentiating the
action along \(Z\in\mathcal M_A(r;G)\) introduces the 
term
\[
  -\int_\Sigma
    \partial_sG_r(s,Z(s,t))\,\nu_\Sigma.
\]
Since \(\|\partial_sG_r\|_{C^0}<\varepsilon\) and \(G_r\)
vanishes outside \((-1,L_r+1)\), the proof of
Lemma~\ref{lem:Floerenergybounds} gives
\[
  E(Z)\leq
  2\|F^\sigma\|_{\mathrm{Hofer}}
  +\operatorname{Vol}(\Sigma,g_\Sigma)\,
    \varepsilon(L_R+2).
\]
Similarly, for \(r\geq1\) and \(s\in[0,L_r]\), the proof of
Lemma~\ref{lem:action-window} gives
\[
  \bigl|\mathbb A_h^\sigma(Z(s,\cdot))-a_A\bigr|
  \leq
  \kappa+\operatorname{Vol}(\Sigma,g_\Sigma)\,
    \varepsilon(L_R+3).
\]
Here the extra \(\varepsilon\) accounts for the difference
between \(\mathbb A_h^\sigma\) and the action including \(G_r\).
The Bochner identity and the mean value inequality in the proof
of Lemma~\ref{lem:Floerbounds} are unchanged, since \(G_r\)
vanishes on \(\{|P|\geq\sigma\}\).
In the integral estimate for the momenta, the forcing terms
\(\beta_r\nabla_{\mathbf q}F^\sigma\) and
\(\beta_r\nabla_PF^\sigma\) are replaced by
\[
  \beta_r\nabla_{\mathbf q}F^\sigma+\nabla_{\mathbf q}G_r,
  \qquad
  \beta_r\nabla_PF^\sigma+\nabla_PG_r.
\]
Thus the same proof applies with
\(\|F^\sigma\|_{C^1}\) replaced by
\(\|F^\sigma\|_{C^1}+\varepsilon\) and with the energy bound
above. The \(C^0\)-bound and Lemma~\ref{lem:localenergy} therefore
hold with constants uniform whenever
\(\varepsilon(L_R+2)\) is bounded.

For \(R_k\to\infty\), choose smooth regular perturbations
\(G^{(k)}\) satisfying
\[
  \|G^{(k)}\|_{C^{\ell+k}}<\varepsilon_k,
  \qquad
  \varepsilon_k(L_{R_k}+2)\to0,
\]
as permitted by Taubes' argument.
Their translates converge to zero in \(C^\infty_{\mathrm{loc}}\),
so the proof of Proposition~\ref{prop:compactness} yields
unperturbed limiting trajectories with action in
\([a_A-\kappa,a_A+\kappa]\).
\end{remark}

\begin{remark}[Compactness for bounded continuation parameters]
For fixed \(R\) and smooth \(G\), the same compactness argument
gives local smooth convergence for sequences in
\(\mathcal M_A^{[0,R]}(G)\).
Outside \([-1,L_R+1]\times\Sigma\), the equation is kinetic.
The spectral decomposition used in Lemma~\ref{lem:expdecay},
together with the uniform bounds on fixed slices at both ends,
gives uniform exponential decay towards the kinetic critical
family. Thus convergence also holds in the weighted spaces
with free asymptotic limits, and
\(\mathcal M_A^{[0,R]}(G)\) is compact.
\end{remark}

\bibliographystyle{plainurl}
\bibliography{biblio} 

\end{document}